\documentclass[oneside, 12pt, tikz,border=10pt]{article}
\usepackage[margin=3cm]{geometry}

\usepackage[utf8]{inputenc}
\usepackage[english]{babel}
\usepackage{float}

\usepackage{comment}

\usepackage{graphicx}
\usepackage{amsthm}   
\usepackage{amsmath}  
\usepackage{amssymb}  
\usepackage{mathabx} 
\usepackage{bm} 
\usepackage{verbatim} 
\usepackage{enumitem} 
\usepackage{cancel}   
\usepackage{multicol}
\usepackage[dvipsnames]{xcolor} 
\usepackage{xspace}
\usepackage{bussproofs-extra}

\usepackage{hyperref}
\hypersetup{
  colorlinks=true,
  citecolor=black,
  linkcolor=black,
  urlcolor=black,
  breaklinks=true,
  bookmarksnumbered=true,
  bookmarksopen=true,
  pdfsubject={},
    pdfkeywords={}
}

\usetikzlibrary{fit,calc,positioning}

\def\boxw{3.0cm}    
\def\cellh{0.65cm}  
\def\colsep{4.4}    
\def\rowsep{2.1}    

\newcommand{\relsym}{\rotatebox{90}{$\subsetneq$}}

\newcommand{\bottomsym}{\Large$=$}

\tikzset{
  cell/.style={draw, thick, minimum width=\boxw, minimum height=\cellh,
               inner sep=0pt, outer sep=0pt, anchor=center},
  group/.style={draw, dashed, rounded corners=6pt, inner sep=12pt},
  grouplabel/.style={font=\large\itshape},
  link/.style={thick}
}
\newcommand{\logicbox}[5]{%
  \node[cell] (#1-2) at #2 {#4};
  \node[cell, above=0pt of #1-2.north, anchor=south] (#1-1) {#3};
  \node[cell, below=0pt of #1-2.south, anchor=north] (#1-3) {#5};
  \node[fit=(#1-1)(#1-3), inner sep=0pt] (#1) {};
}

\newcommand{\thediagram}{%
\begin{tikzpicture}[every node/.append style={font=\normalsize}]
\def\xA{0}               
\def\xB{\colsep}         
\def\xC{2*\colsep}       
\def\xD{3*\colsep}       

\logicbox{PLplus}{(\xA, \rowsep)}{${\PL}^{+}(\PA)$}{$\RC_1$}{$\mathsf{PTIME}$}
\logicbox{RL}{(\xA,-\rowsep)}{$\RL(\PA)$}{$\RC_1$}{$\mathsf{PTIME}$}
\node at (\xA,0) {\rotatebox{90}{$=$}};

\logicbox{PL}{(\xB,0)}{$\PL(\PA)$}{$\gl$}{$\mathsf{PSPACE}$-compl.}
\logicbox{TPL}{(\xC,0)}{$\TPL(\PA)$}{$\gls$}{$\mathsf{PSPACE}$-compl.}

\logicbox{TPLplus}{(\xD, \rowsep)}{$\TPL^{+}(\PA)$}{$\RCS_{1}$}{$\mathsf{PTIME}$}
\logicbox{TRL}{(\xD,-\rowsep)}{$\TRL(\PA)$}{$\RC_{1}$}{$\mathsf{PTIME}$}
\node at (\xD,0) {\relsym};

\node[group, fit=(PLplus)(RL),   label={[grouplabel]above:Dashkov}]    (G1) {};
\node[group, fit=(TPLplus)(TRL), label={[grouplabel]above:This paper}] (G3) {};
\node[group, fit=(PL)(TPL),      label={[grouplabel]above:Solovay}]    (G2) {};

\draw[link] (PLplus.east) -- (PL.west);
\draw[link] (RL.east)     -- (PL.west);
\draw[link] (PL.east)     -- (TPL.west);
\draw[link] (TPL.east)    -- (TPLplus.west);
\draw[link] (TPL.east)    -- (TRL.west);

\node[inner sep=5pt] (eqbottom) at ($(RL.east)!0.5!(TRL.west)$) {\bottomsym};
\draw[link] (RL.east) -- (eqbottom.west);   
\draw[link] (eqbottom.east) -- (TRL.west);  
\end{tikzpicture}%
}

\newcommand{\theOtherDiagram}{%
\begin{tikzpicture}[every node/.append style={font=\normalsize}]
\def\xA{0}               
\def\xB{\colsep}         
\def\xC{2*\colsep}       
\def\xD{3*\colsep}       

\logicbox{PLplus}{(\xA, \rowsep)}{$\QPL^{+}(\PA)$}{$\QRC$}{$\mathsf{NP}$-compl.}
\logicbox{RL}{(\xA,-\rowsep)}{$\QRL(\PA)$}{$\QRC$}{$\mathsf{NP}$-compl.}
\node at (\xA,0) {\rotatebox{90}{$=$}};

\logicbox{PL}{(\xB,0)}{$\QPL(\PA)$}{n.a.}{$\Pi^0_2$-compl.}
\logicbox{TPL}{(\xC,0)}{$\TQPL(\PA)$}{n.a.}{$\Pi^0_1(\varnothing^\omega)$-compl.}

\logicbox{TPLplus}{(\xD, \rowsep)}{$\TQPL^{+}(\PA)$}{$\QRCS_1$}{? $\leq \mathsf{NP}$}
\logicbox{TRL}{(\xD,-\rowsep)}{$\TQRL(\PA)$}{$\QRC$}{$\mathsf{NP}$-compl.}
\node at (\xD,0) {\relsym};

\node[group, fit=(PLplus)(RL),   label={[grouplabel]above:Borges-Joosten}]    (G1) {};
\node[group, fit=(TPLplus)(TRL), label={[grouplabel]above:This paper}] (G3) {};
\node[group, fit=(PL)(TPL),      label={[grouplabel]above:Vardanyan-Boolos-McGee}]    (G2) {};

\draw[link] (PLplus.east) -- (PL.west);
\draw[link] (RL.east)     -- (PL.west);
\draw[link] (PL.east)     -- (TPL.west);
\draw[link] (TPL.east)    -- (TPLplus.west);
\draw[link] (TPL.east)    -- (TRL.west);

\node[inner sep=5pt] (eqbottom) at ($(RL.east)!0.5!(TRL.west)$) {\bottomsym};
\draw[link] (RL.east) -- (eqbottom.west);   
\draw[link] (eqbottom.east) -- (TRL.west);  
\end{tikzpicture}%
}

\usepackage{cleveref}
\usepackage[numbers]{natbib}   

\theoremstyle{definition}
\newtheorem{theorem}{Theorem}[section]
\newtheorem{definition}[theorem]{Definition}
\newtheorem{lemma}[theorem]{Lemma}
\newtheorem{corollary}[theorem]{Corollary}
\newtheorem{proposition}[theorem]{Proposition}

\makeatletter
\newcommand{\inspect}[1]{%
  \def\inspectspace{\mskip3mu\relax}
  \sbox\z@{$#1$}
  \sbox\tw@{\thickmuskip=0mu$#1$}
  \ifdim\wd\tw@<\wd\z@ \def\inspectspace{\mskip9mu\relax}\fi 
}
\makeatother

\DeclareMathOperator{\Existsa}{\exists}
\newcommand{\Exists}[1]{
  \inspect{#1}
  \Existsa #1 \inspectspace
}

\DeclareMathOperator{\Foralla}{\forall}
\newcommand{\Forall}[1]{
  \inspect{#1}
  \Foralla #1 \inspectspace
}

\newcommand{\M}{\mathcal{M}}

\newcommand{\la}{\langle}
\newcommand{\ra}{\rangle}

\newcommand{\N}{\mathbb{N}}
\newcommand{\PA}{\mathsf{PA}}

\newcommand{\gl}{\mathsf{GL}}
\newcommand{\gls}{\mathsf{GLS}}

\newcommand{\QPL}{\mathsf{QPL}}
\newcommand{\RC}{\mathsf{RC}}
\newcommand{\QRC}{\mathsf{QRC_1}}

\newcommand{\RCS}{\mathsf{RCS}}
\newcommand{\QRCS}{\mathsf{QRCS}}

\newcommand{\TQPLmodels}{\models_{\mathbb{N}}}

\newcommand{\PL}{\mathsf{PL}}
\newcommand{\TPL}{\mathsf{TPL}}
\newcommand{\TQPL}{\mathsf{TQPL}}
\newcommand{\RL}{\mathsf{RL}}
\newcommand{\TRL}{\mathsf{TRL}}
\newcommand{\TQRL}{\mathsf{TQRL}}

\newcommand{\PLSP}{\mathsf{PL}^+}
\newcommand{\QRL}{\mathsf{QRL}}

\newcommand{\calc}{\ensuremath{\mathrm{GRC1}}\xspace}
\newcommand{\qcalc}{\ensuremath{\mathrm{GQRC1}}\xspace}

\newcommand{\fv}{\normalfont{\text{fv}}} 
\newcommand{\mdepth}{\normalfont{\text{d}}_\Diamond} 

\renewcommand{\vec}[1]{\bm{#1}}

\newcommand{\gnum}[1]{\ulcorner #1 \urcorner} 

\newcommand{\xaltern}[1]{\sim_{#1}} 

\newcommand{\subst}[2]{[#1 {\leftarrow} #2]} 

\newcommand{\fs}{^{*}} 
\newcommand{\fsT}{^{*_{T}}} 
\newcommand{\fsPA}{^{*_{\PA}}} 

\newcommand{\ofs}{^{\circledast}} 
\newcommand{\ofsT}{^{\circledast_{T}}} 
\newcommand{\ofsPA}{^{\circledast_{\PA}}} 

\newcommand{\is}{^{\circ}} 
\newcommand{\isT}{^{\circ_{\tau}}} 
\newcommand{\isPA}{^{\circ_{\PA}}}

\newcommand{\ois}{^{\circledcirc}} 
\newcommand{\oisPA}{^{\circledcirc_{\PA}}}

\newcommand{\umod}{\  \normalfont{\text{mod}} \ } 

\newcommand{\Lb}{\mathcal{L}_\Box}
\newcommand{\Lbf}{\mathcal{L}_{\Box, \forall}}

\newcommand{\lang}{\ensuremath{\mathcal L^+_{\Diamond}}\xspace}
\newcommand{\qlang}{%
  \ensuremath{\mathcal{L}^{+}_{\Diamond, \forall}}\xspace}

  \title{The Strictly Positive Fragment of the True Quantified Provability Logic of Peano Arithmetic}
\author{ Joost J. Joosten\thanks{\url{jjoosten@ub.edu}} \and Cosimo Perini Brogi\thanks{\url{cosimo.perinibrogi@imtlucca.it}}
\and Dick de Jongh\thanks{\url{d.h.j.dejongh@uva.nl}} }
  \date{\today}
  
\begin{document}

\maketitle

\begin{abstract}
    The quantified provability logic of Peano arithmetic and related theories is known to be $\Pi^0_2$-complete. However, the strictly positive fragment of this highly undecidable logic is known to be decidable and NP-complete \cite{BorgesJoosten:2023:Escape, Nedeljkovic:2026:sequentcalculusquantifiedreflectionArxiv}. 
    The true quantified provability logic of Peano arithmetic $\TQPL (\PA)$ and related theories is known to be non-arithmetical \cite{Artemov:1985:NonArithmeticityTQPL,BoolosMcGee:1987:DegreeOfPredPL}. 
    
    In this paper we prove that the strictly positive fragment of $\TQPL (\PA)$ is also decidable with $\mathsf{NP}$ upper bound. To the best of our knowledge, this is the first time that moving from the full logic to its strictly positive fragment causes a drop in complexity all the way from non-arithmetical down to decidable. 

    Thus, the main results of this paper are the determination of the strictly positive fragments of both the propositional and predicate version of the true  provability logic of $\PA$ and related theories. In addition, we determine the propositional and predicate logical versions of the true reflection logic of $\PA$ and related theories. These logics and fragments are related to each other, their computational complexity is gauged, and we present proof systems for them. 
\end{abstract}

\section{Introduction}

The notion of provability is fundamental to logic. The structural properties of provability are typically described using a modal operator $\Box$ that denotes provability. 

\subsection{Propositional provability and reflection logics}\label{section:PropLogics}
Basic provability logic is formulated in a propositional language $\Lb$ whose formulas are generated by
\[
A ::= \bot \mid p \mid (A\to A) \mid \Box A
\]
where $p$ comes from a countable set of propositional variables. The other connectives are defined as usual with $\neg A := (A\to \bot)$ and $\Diamond A := \neg \Box \neg A$. The basic Gödel-Löb provability logic $\gl$ is defined (\cite{Boolos:1993:LogicOfProvability}
) in the language $\Lb$ through its axioms and rules. The axioms are all the classical logical tautologies, all distribution axioms $\Box (A \to B) \to (\Box A  \to \Box B)$ and all instances of Löb's axiom $\Box (\Box A  \to A) \to \Box A$. The rules are modus ponens $\cfrac{A \to B \ \ \ \ A}{B}$ and necessitation $\cfrac{A}{\Box A}$. 

 In this paper we shall focus on Peano arithmetic ($\PA$) but the general theory and the results have a much wider scope. 
For formal theories like Peano Arithmetic ($\PA$), as per Gödel's seminal work \cite{Godel:1931:Incompleteness} we have a natural arithmetical predicate $\Box_\PA(\cdot)$ that is true exactly for the Gödel numbers of $\PA$-provable sentences:
\begin{equation}\label{equation:definitionOfProvabilityPredicate}
  \PA \vdash A \iff \mathbb N \vDash \Box_\PA (\gnum{A}).
\end{equation}
Here, $\gnum{A}$ denotes the Gödel numbering of the formula $A$ but when the context makes this unambiguous, we shall simply ignore the difference between a formula, its Gödel number or even the numeral of the Gödel number. As always, numerals are syntactic terms that denote a number and $\overline n$ denotes the numeral that denotes the number $n$. We will use the notation $\Box_T$ to denote the natural provability predicate of a recursively enumerable theory $T$ in the sense of \eqref{equation:definitionOfProvabilityPredicate}.

Propositional modal logical formulas are related to mathematical theories using formalized provability predicates and so-called \emph{realizations}.
In the context of Peano  arithmetic, a particular realization $\cdot\fs$ maps propositional variables to sentences in the language of $\PA$ and this map is extended to any formula by stipulating that it commutes with implication, $\bot$ is mapped to $(0=1)$, and the modal operator is mapped to a formalized provability predicate as in \eqref{equation:definitionOfProvabilityPredicate}, that is: ~$(\Box A)\fsPA := \Box_\PA A\fsPA$. Using realizations we define the provability logic $\PL(T)$ of a theory $T$ that contains arithmetic. In particular,
\begin{equation}\label{eqDefinition:PL(PA)}
\PL(\PA) := \{ A \in \mathcal L_\Box \mid \text{for any }\cdot\fs, \text{ we have } \PA \vdash A\fsPA \}.
\end{equation}
Solovay proved the arithmetical completeness theorem for $\gl$ determining the provability logic of Peano Arithmetic and similar theories \cite{Solovay:1976,  JonghJumeletMontagna:1991}.
\begin{theorem}\label{thm:PL}
    $\PL(\PA) = \gl$.
\end{theorem}

From the mere definition of $\PL(\PA)$ as in \eqref{eqDefinition:PL(PA)} we get a $\Pi^0_2$ complexity upper bound. However, it is known that $\PL(\PA)$ is decidable and $\mathsf{PSPACE}$ complete \cite{Segerberg:1971, Chagrov:1985:GLPSPACE, Svejdar:2003:GLWithOneAtomPSPACE}. Another way to link (fragments of) propositional modal logic to arithmetic goes through what we here call \textit{theorizations}. 
 A theorization $\cdot\is$ maps a propositional variable $p$ to a recursively enumerable axiomatization $p\is$ of a theory\cite{Dashkov:2012:PositiveFragment,Beklemishev:2014:PositiveLogicsUniformReflection}. Thus, as we shall see below, modal formulas will denote axiomatizations of theories instead of arithmetical formulas. Since it is not clear what, for example, the negation of a theory would mean, in this tradition it is common to restrict the propositional language to the so-called \textit{strictly positive fragment}.
 The strictly positive propositional language $\lang$ is generated by
\[
A ::= \top \mid p \mid (A\land A) \mid \Diamond A
\]
where $p$ comes again from a countable set of propositional variables. A theorization $\cdot\is$ is extended over some recursively enumerable base theory $T$ as follows. With $\tau(u)$ a $\Sigma_1$ formula with a single free variable $u$ that is exactly true on Gödel numbers of axioms of $T$, we define $\top\is:=\tau$. To indicate the dependency on $\tau$ we shall often write $\isT$. As mentioned, $p\is$ denotes a $\Sigma_1$ formula that axiomatizes some theory extending $T$ and we understand that $p\isT$ has the same free variable $u$. The denotation of a conjunction $(A\wedge B)\isT$ will be the union of the theories denoted by $A\isT$ and $B\isT$ so that for formula that defines the axiom sets we get a disjunction: $(A\wedge B)\isT := A\isT \vee B\isT$. This may look strange at first but makes a lot of sense: you are an axiom of the union if you are an axiom of the first or of the second theory. The denotation $(\Diamond A)\is$ will typically involve some reflection principle. In this paper, it will denote the base theory extended with uniform $\Pi^0_1$ reflection: $T\cup \{ \Box_{A\isT} \pi \to \pi \mid \pi \in \Pi^0_1\}$. In analogy with provability logic, one can now define (\cite{Dashkov:2012:PositiveFragment,Beklemishev:2014:PositiveLogicsUniformReflection}) what we call the reflection logic of an arithmetical theory.

\begin{equation}\label{equation:RLone(T)} 
\RL_1(T) := \{ \la A , B \ra \mid A,B \in \lang \ \mbox{and, } \ \Forall{\cdot\is} T \vdash \Forall{\theta} (\Box_{B\isT} \theta \to \Box_{A\isT}\theta)\}.
\end{equation}

It is common to consider a strictly positive logic containing modalities for various reflection principles like all $\Pi^0_{n+1}$ reflection principles with $n<\omega$. In general, $\RL_\Lambda(T)$ will have a modality for each ordinal $\alpha < \Lambda$. In this paper, we only consider the reflection calculus with one modality, hence subscript 1 in $\RL_1(T)$.

Reflection calculus is in a sense clearly more restrictive than provability logic: there are simply fewer connectives available and in particular, disjunctions and implications are not allowed. In another sense, Reflection calculus is more general since propositional variables will denote theories or, better said, computably enumerable axiomatizations of theories.

Various reflection principles can be related to provability. In particular, the plain consistency statement over a theory $T$ is provably equivalent to $\Pi^0_1$ reflection over $T$ whence the $\Diamond$ modality provably behaves the same under the $\cdot\isT$ translation as under the $\cdot\fsT$ translation. The strictly positive fragment of a provability logic is readily defined:
\begin{equation}\label{equation:PLSP(T)}
\PLSP(T) \ :=\ \{ \la A,B\ra  \mid A,B \in \lang \text{and, for any }\cdot\fs, \text{ we have } T \vdash A\fsT \to B\fsT \}.
\end{equation}
We recall that $\Diamond$ is shorthand for $\neg \Box \neg$ so that $\Diamond_\PA$ refers to consistency in the sense of $\neg \Box_\PA \neg$.
It is a non-trivial fact that $\RL_1(\PA) = \PLSP (\PA)$ \cite{Dashkov:2012:PositiveFragment}. The modal logic $\gl$ characterizes $\PL(\PA)$ and likewise we have a modal system $\RC_1$ as given in Definition
\ref{definition:RC}
 that characterizes $\RL_1(\PA)$. 
 In Theorem \ref{theorem:Dashkov} below, we state Dashkov's theorem \cite{Dashkov:2012:PositiveFragment} for Peano arithmetic but it is known to hold for a large class of theories. 
\begin{theorem}\label{theorem:Dashkov}
    $\RL_1(\PA) = \PLSP (\PA) = \RC_1$.
\end{theorem}
Often, Dashkov's theorem is stated without any reference to arithmetic semantics: $\RC_1$ characterizes the strictly positive fragment of $\gl$. Moreover, it is well-known that $\RC_1$ is decidable in quadratic time so, certainly $\mathsf{PTIME}$.

\subsection{Quantified provability and reflection logics}

Provability logic already is quite expressive and useful but cannot express properties like the reverse Barcan formula\footnote{In the literature, one often reads $\Box_\PA  \varphi (\dot x)$ or $\Box_\PA  \varphi (\gnum{\overline x})$ or $\Box_\PA  \varphi (\overline x)$ where we simply write $\Box_\PA  \varphi (x)$: a formula with free variable $x$ expressing that the (possibly non-standard) formula $\varphi(\overline x)$ is provable in $\PA$ in the sense of \eqref{equation:definitionOfProvabilityPredicate}.}: $\PA \vdash \Box_\PA \forall x \varphi (x) \to \forall x \Box_\PA  \varphi (x)$. If one wishes to express such properties in a modal setting one has to resort to first order modal logic the language $\Lbf$. Since we will be interested in proof systems, we will choose the bound and free variables from different alphabets. In our treatment, we will not work with equality or function symbols. Given these choices we can define the predicate modal language.
\begin{definition}\label{definition:Lbf}
We fix a finite alphabet $\Sigma$ that consists of predicate symbols and constants. The predicate symbols $R_0, \ldots, R_m$ each come with an arity as usual: the number of arguments it predicates on. The constants of $\Sigma$ have names among $c_0,\dots, c_k$. For each alphabet $\Sigma$, the corresponding language $\Lbf^\Sigma$ uses bound variables from the set $\{x_i\}_{i\in \omega}$ and free variables from the set $\{ v_i\}_{i\in \omega}$. The \emph{$\Sigma$-terms} of $\Lbf^\Sigma$ are denoted by $t_j$ and, in this restricted language, a term is a free variable $v_i$ or a constant $c_l$ from $\Sigma$. The formulas of $\Lbf^\Sigma$ are given by the following grammar.
\[
A ::= \bot \mid S(t_1,\ldots,t_k) \mid (A\to A)  \mid \Box A \mid \forall x_i\,A\subst{v_i}{x_i}.
\]
where $S$ is some relation symbol in $\Sigma$, where $k$ is the arity of $S$ and where the $t_i$ are $\Sigma$-terms. We use the notation $A\subst{v_i}{x_i}$ to denote the string (strictly speaking it is not a formula) that arises by substituting $x_i$ at every occurrence of $v_i$ in $A$.
\end{definition}
We shall mostly simply omit reference to the alphabet $\Sigma$. Now that we have fixed the predicate modal language, we can generalize all the definitions from Section \ref{section:PropLogics} to the setting of predicate modal logic. In this setting, choosing bound and free variables coming from different alphabets, turns out to particularly convenient. 

When we relate $\Lbf$-formulas to formulas of $\PA$, we follow \cite{BorgesJoosten:2023:Escape} and map modal free variables $v_i$ to variables $y_i$ ranging over numbers, and constants $c_j$ to variables $z_j$. We will denote a finite list of free variables $v_i$ by $\vec{v}$ and likewise for bound variables and constants. A realization $\cdot\fs$ is as before with the only difference that $S(\vec{v},\vec{c})$ will be mapped to $\varphi(\vec{y},\vec{z})$. Here, $\varphi$ is a formula in the language of $\PA$ whose number of free variables is exactly the arity of the relation symbol $S$. Different choices of $\varphi$ correspond to different realizations  $\cdot\fs$. Without loss of generality, we may assume that the bound variables of $\varphi$ come from yet another different alphabet to avoid variable clashes. After all these considerations the following definition is a natural generalization of propositional provability logic from \eqref{eqDefinition:PL(PA)}.

\begin{equation}
    \QPL(\PA) := \{ A \in \mathcal L_{\Box,\forall} \mid \text{for any }\cdot\fs, \text{ we have } \PA \vdash \Forall{\vec y, \vec z} A\fsPA \}.
\end{equation}
Contrary to the decidable $\PL(\PA)$, the logic $\QPL(\PA)$ is as hard as its a-priori upper bound: $\Pi^0_2$ complete \cite{Vardanyan:1986:ArithComplexityProvLogics, McGee:1985:TruthAndNecessityPhD}. Bad as this may be, the complexity of the strictly positive fragment of $\QPL(\PA)$ and related theories is proven to be decidable in \cite{BorgesJoosten:2023:Escape, BorgesJoosten:2024:SPLHA} and of complexity $\mathsf{NP}$-complete (\cite{Nedeljkovic:2026:sequentcalculusquantifiedreflectionArxiv} and independently \cite{PeriniJoosten:2027:ModelsComplexityQRC}). Omitting mention of the alphabet $\Sigma$, we define the strictly positive predicate modal language \qlang whose formulas are generated by the following grammar:
\[
A ::= \top \mid S(t_1,\ldots,t_k) \mid (A\land A) \mid \forall x_j\,A\subst{v_j}{x_j} \mid \Diamond A.
\]
where $S$ is some relation symbol in $\Sigma$, where $k$ is the arity of $S$ and where the $t_i$ are $\Sigma$-terms. In analogy with \eqref{equation:PLSP(T)} we now define the strictly positive quantified provability logic.
\begin{equation}\label{equation:QPLSP(T)}
\QPL^+(T) \ :=\ \{ \la A,B\ra  \mid A,B \in \qlang \text{and, for any }\cdot\fs, \text{ we have } T \vdash \Forall{\vec y, \vec z}\big(A\fsT \to B\fsT\big) \}.
\end{equation}
Just like $\PL^+(\PA)$ counted with the purely modal characterization $\RC_1$, also $\QPL^+(T)$ can be characterized through the modal system $\QRC$  as introduced in \cite{BorgesJoosten:2020:QRC1AiML} and presented below in Definition \ref{definition:QRC1}.

In the tradition of reflection logics, we can also relate modal logical formulas to axiomatizations of theories through the above mentioned theorizations. In the quantified setting, a theorization will be a parametrized formula that axiomatizes a theory in the language of arithmetic.
Our formulas are thus related to arithmetic through theorizations $\cdot\is$ that map $n$-ary predicate symbols to c.e.~axiomatizations of theories with one free variable $u$ and indexed by $n$ parameters (details can be found in \cite{BorgesJoosten:2023:Escape}). Given a $\Sigma^0_1$ axiomatization $\tau$ of some theory $T$, we define $\top\is :=\tau(u)$ and extend $\cdot\is$ to composite formulas such that conjunctions are interpreted 
the unions of the corresponding axiom sets ($(\varphi \land \psi)\isT := \varphi\isT \lor \psi\isT$), and universal quantification corresponds to an infinite union ($(\Forall{x} \varphi)\isT := \Exists{y} \varphi\isT$, where $y$ is the arithmetical variable corresponding to the modal variable $x$). Since we want all theories to extend the basic theory $T$, in particular we will set $S(\vec{x}, \vec{c})\isT : = S(\vec{x},\vec{c})\is \lor \tau(u)$ and refer the reader to \cite{BorgesJoosten:2023:Escape} for more details and motivation.
In analogy with \eqref{equation:RLone(T)} we can now define the quantified reflection logic of a theory.
\begin{equation}\label{equation:QRL(T)}
\QRL(T) := \{ \la A , B \ra \mid A,B \in \qlang \ \mbox{and, } \ \Forall{\cdot\is} T \vdash \Forall{\theta} \Forall{\vec y, \vec z} (\Box_{B\isT} \theta \to \Box_{A\isT}\theta)\}.
\end{equation}
An analogue of Theorem \ref{theorem:Dashkov} --Dashkov's theorem--  is readily formulated and has been proven in \cite{BorgesJoosten:2023:Escape} where in addition the arithmetic-free version is proven that relates $\QRC$ to the quantified version of $\gl$.
\begin{theorem}\label{theorem:DashkovForQRC}
$\QPL^+(\PA) = \QRL(\PA) = \QRC$.
\end{theorem}

\subsection{Truth entering the scene: propositional}

In \cite{BorgesJoosten:2023:Escape}, the authors proved Theorem \ref{theorem:DashkovForQRC} which can be seen as Dashkov's Theorem for quantified provability logic. Moving from the full quantified provability logic to the strictly positive fragment comes with a drop in complexity: from $\Pi^0_2$-complete to rather low in the decidable realm ($\mathsf{NP}$-complete). Since the complexity of the true quantified provability logic of $\PA$ is $\Pi_1^0(\varnothing^\omega)$-complete, the question naturally arises: what drop in complexity do we get if we move to the strictly positive fragment of true quantified provability logic. In this paper we establish that again, we drop all the way to decidable with an $\mathsf{NP}$ upperbound. To make this theorem and the context precise, in this subsection we will introduce the protagonists.

Solovay's seminal paper \cite{Solovay:1976} defined the true provability logic of $\PA$ in the canonical way as follows.
\begin{equation}\label{equation:TPL(PA)}
\TPL(\PA) := \{ \varphi \in \mathcal L_\Box \mid \text{for any }\cdot\fs, \text{ we have } \mathbb N \vDash \varphi\fsPA \}
\end{equation}
Solovay defined the logic $\gls$ as axiomatized by all theorems of $\gl$ and all axioms of the form $\Box A \to A$ where the only rule is modus ponens. The logic $\gls$ was proven to be the syntactic characterization of $\TPL(\PA)$ and moreover, $\gls$ has a simple (and clearly, polytime) reduction to $\gl$ as shown in the following theorem due to Solovay \cite{Solovay:1976}.
\begin{theorem}\label{theorem:SolovayGLS}
Let $F,G$ be formulas of $\Lb$.
\[
\forall \fs \, \mathbb{N} \models G^* \ \Longleftrightarrow \ \gls \vdash G \ \Longleftrightarrow \ \gl \vdash \Big( \bigwedge_{\Box F \in G} \Box F \to F\Big)\ \to G.
\]
\end{theorem}
The reduction of $\gls$ to $\gl$ yields a $\mathsf{PSPACE}$ upperbound to the complexity of $\gls$. The next theorem is a simple observation that yields a simple reduction in the other direction whereby we establish $\mathsf{PSPACE}$-completeness of $\gls$. To the best of our knowledge, this is the first time that $\mathsf{PSPACE}$-completeness is explicitly established.

\begin{theorem}\label{theorem:GLSCompletenessAndReduction2GL}
The logic $\gls$ is $\mathsf{PSPACE}$-complete and 
\begin{equation}\label{equation:ReductionGL2GLS}
\gl \vdash A \ \ \Longleftrightarrow \ \ \gls \vdash \Box A
\end{equation}
\end{theorem}

\begin{proof}
Once we have proven \eqref{equation:ReductionGL2GLS} we establish a $\mathsf{PSPACE}$ lowerbound. Since Theorem \ref{theorem:GLSCompletenessAndReduction2GL} gives a $\mathsf{PSPACE}$ upperbound, this yields a $\mathsf{PSPACE}$ completeness. 

We now see \eqref{equation:ReductionGL2GLS}. If $\gl \vdash A$, by necessitation, $\gl\vdash \Box A$ whence $\gls \vdash \Box A$.

The other direction makes essential use of the arithmetical semantics yet it would be nice to have a purely syntactic proof. If $\gls \vdash \Box A$, then $\mathbb{N}\vDash \Box_\PA A$ by the soundness part of Solovay´s theorem, Theorem \ref{theorem:SolovayGLS} whence by the property \eqref{equation:definitionOfProvabilityPredicate} of the $\Box_\PA$ predicate we conclude $\PA \vdash A$.
\end{proof}

In light of the above, it is natural to consider the strictly positive fragment of the true provability logic of an arithmetical theory $T$. 
\begin{equation}
\label{eq:true3}
\TPL^+(T) := \{ \la A,  B\ra \mid A,B \in \lang \ \& \ \Forall{\cdot\fs} \N \vDash (A\fsT \to B\fsT) \}
\end{equation}
In Section \ref{section:TPLandTRL} of this paper, we determine $\TPL^+ (T)$ for $T$ for a wide range of theories and, in particular, Peano arithmetic. In the same section, we also determine the true reflection logic of Peano arithmetic and similar theories which is naturally defined as:

\begin{equation}\label{equation:TRLone(T)}
\TRL_1(T) := \{ \la A , B \ra \mid A,B \in \lang \ \mbox{and, } \ \Forall{\cdot\is} \mathbb{N} \vDash \Forall{\theta} (\Box_{B\isT} \theta \to \Box_{A\isT}\theta)\}.
\end{equation}

In Section \ref{section:TPLandTRL} we will prove various results about true provability and reflection logic. All these results can be combined in a version of Dashkov's theorem. Since one equality in the theorem becomes a strict inclusion, the picture becomes slightly more subtle and can be summarized in the  following theorem.

\begin{theorem}\label{theorem:DashkovThmForTPL}
$\RC_1 = \TRL (\PA) \subsetneq \TPL^+ (\PA) = \RCS_1$.    
\end{theorem}

\subsection{Truth entering the scene: quantified}

The true quantified provability logic $\TQPL(T)$ 
of an arithmetical theory $T$ is defined in analogy to the true provability logic in a natural way:

\begin{equation}
    \TQPL(T) := \{ A \in \mathcal L_{\Box,\forall} \mid \text{for any }\cdot\fs, \text{ we have } \mathbb{N} \models A\fsT \}.
\end{equation}
Building upon results of Montagna (\cite{Montagna:1984:OnQPL}), Artemov could prove that $\TQPL(\PA)$ is non-arithmetical \cite{Artemov:1985:NonArithmeticityTQPL}.
Next, Boolos and McGee \cite{BoolosMcGee:1987:DegreeOfPredPL} showed that $\TQPL(\PA)$ is as complex as possible: $\Pi^0_1$ complete in the set of true arithmetic. With the computational complexity being so high, it makes it all the more interesting to wonder about the strictly positive fragment of this logic which is naturally defined as:

\begin{equation}
\TQPL^+(T) := \{ \la A,  B\ra \mid A,B \in \qlang \ \& \ \Forall{\cdot\fs} \N \vDash (A\fsT \to B\fsT ) \}.
\end{equation}

With $A,B \in \lang$, we will write $A\TQPLmodels B$ for $\la A, B\ra \in \TPL^+(\PA)$. As mentioned, if we were to be precise, we should mention the relevant theory used for the translation of modal formulas as well in the notation, for example $A\TQPLmodels^\PA B$ to flag that $\Box$ is translated to $\Box_\PA$. Since we are presenting the results for $\PA$ in this paper we shall just write $A\TQPLmodels B$ instead. In Section \ref{section:TQPLandTQRL} we will determine $\TQPL^+(\PA)$ showing it to be decidable with $\mathsf{NP}$ upperbound
and the results hold for a wide range of theories related to $\PA$. In the same section, we also determine the true quantified reflection logic $\TQRL (T)$ of an arithmetical theory $T$ which is naturally defined as 
\begin{equation}\label{equation:TQRL(T)}
\TQRL_1(T) := \{ \la A , B \ra \mid A,B \in \qlang \ \mbox{and, } \ \Forall{\cdot\is} \mathbb{N} \vDash \Forall{\theta} \Forall{\vec y, \vec z}(\Box_{B\isT} \theta \to \Box_{A\isT}\theta)\}.
\end{equation}
Par abus de langage we will also write $A\TQPLmodels B$ for $\la A, B\ra \in \TQPL^+(\PA)$  with $A,B\in \qlang$. The context will always disambiguate this overloaded notation.

In Section \ref{section:TQPLandTQRL} we will prove various results about true quantified provability and reflection logic. Those results can again be combined in a version of Dashkov's theorem.

\begin{theorem}\label{theorem:DashkovThmForTQPL}
$\QRC = \TQRL (\PA) \subsetneq \TQPL^+ (\PA) = \QRCS_1$.    
\end{theorem}

\subsection{AI declaration}
We did not use a single prompt to write this paper: not for the literature, not for the math, not for the writing. We quite enjoyed writing the paper and coming up with all the maths ourselves. For the typesetting of the diagrams in the concluding section, Vicent Navarro Arroyo most kindly helped us, and he may have used AI for this typesetting.

\section{Preliminaries}
In this section, we define the proof systems and semantics of the relevant logics $\RC_1$ and $\QRC$. Our presentation will be a minor variation and simplification of earlier treatments in the literature. In the last subsection \ref{section:MinimalCounterModels} we prove some new lemmas that are needed later in the paper.

\subsection{The propositional reflection calculus $\RC_1$}
\begin{definition}[$\RC_1$]\label{definition:RC}
The calculus of $\RC_1$ generates judgments of the form $A\vdash B$ with $A,B \in \lang$. The logic $\RC_1$ is the smallest set of judgments so that:
\begin{multicols}{2}
\begin{enumerate}[label=\upshape(\roman*),ref=\thetheorem.(\roman*)]
  \item $A \vdash \top$ and $A \vdash A$;
  \item $A \land B \vdash A$ and $A \land B \vdash B$;
  \item if $A \vdash B$ and $A \vdash C$, then\\$A \vdash B \land C$;
  \item if $A \vdash C$ and $C \vdash B$, then $A \vdash B$;\label{rule:cut}
  \item if $A \vdash B$, then $\Diamond A \vdash \Diamond B$;\label{rule:necessitation}
    \item $\Diamond \Diamond A \vdash \Diamond A$; \label{ax:transitivity}
\end{enumerate}
\end{multicols}
\end{definition}

If $A \vdash B$, we say that $B$ follows or is derivable from $A$ in $\RC_1$. 
Standard relational semantics can be defined for $\RC_1$.

\begin{definition}
An $\RC_1$ model $\mathsf{M}$ is a triple $\langle W, R, V\rangle$ where $W$ is a non-empty finite domain with a predestined root element $1$ and where $R$ is a binary, transitive, irreflexive relation on $W$ making it into a finite tree with root $1$. The valuation $V$ maps propositional letters $p$ to the set of worlds $V(p)$ where we say that $p$ holds/is true/is forced. The forcing relation is defined as 
\begin{multicols}{2}
\begin{enumerate}
    \item 
    $\mathcal{M}, x\Vdash \top$ for all $x \in W$;
    \item 
    $\mathcal{M}, x\Vdash p \ :\Longleftrightarrow \ x\in V(p)$;
    \item 
    $\mathcal{M}, x{\Vdash} A\wedge B  :\Leftrightarrow  \mathcal{M}, x{\Vdash} A  \&  \mathcal{M}, x{\Vdash} B$;
    \item 
    $\mathcal{M}, x{\Vdash} \Diamond A :\Leftrightarrow \exists y\,(xRy  \& \mathcal{M}, y{\Vdash} A)$.
\end{enumerate}
\end{multicols}
We will write $A\models_{\RC_1} B$ if for all $\RC_1$ models $\mathcal{M}$ we have that if $\mathcal{M},1\Vdash A$, then $\mathcal{M},1\Vdash B$. 
\end{definition}

When clear from the context we will omit the mention of $\mathcal{M}$ and simply write, for example, $1\Vdash A$.
The relational semantics is adequate for $\RC_1$ in the sense of the following soundness and completeness theorem.

\begin{theorem}
For $A,B \in \lang$, the syntactic and semantic consequence relations coincide: $A\vdash_{\RC_1} B \Longleftrightarrow A\models_{\RC_1} B$.
\end{theorem}

\begin{proof}
The proof is in \cite{Dashkov:2012:PositiveFragment} by taking the $R_n$ relations empty for $n>0$ using the fact that $RC$ is conservative over any of its fragments \cite{BeklemishevFernandezJoosten:2014:LinearlyOrderedGLP}.
\end{proof}

\subsection{The predicate reflection calculus $\QRC$}

We shall now give a definition of $\QRC$ that is an unessential variation of the presentation in \cite{BorgesJoosten:2023:Escape}. The difference is that we work under the conventions of Definition \ref{definition:Lbf} and \qlang from above. In particular, bound and free variables come from different alphabets.
Moreover, the signature contains relation symbols of fixed finite
arity and individual constants $c\in \mathsf{Cons}$, but no function symbols and no
equality.  Terms are therefore
$t ::= x \mid c$.
As above, the expression $A\subst{v_i}{t}$ denotes the formula $A$ with all occurrences of the variable $v_i$ simultaneously replaced by the term $t$. The free variables of a formula $A$ are defined as usual and denoted $\fv (A)$.

  


\begin{definition}[$\QRC$]\label{definition:QRC1}
  Let $\Sigma$ be a signature and $A$, $B$, and $C$ be any formulas in \qlang over that signature. All axioms and rules of $\RC_1$ in this language are also axioms and rules of $\QRC$. The logic $\QRC$ is the smallest set of judgements $A\vdash B$ that in addition is closed under the following rules:
\begin{multicols}{2}
\begin{enumerate}[label=\upshape(\roman*),ref=\thetheorem.(\roman*)]
  
  \item if $A \vdash B$, then $A \vdash \Forall{x_j} B\subst{v_i}{x_j}$\\($v_i \notin \fv(A)$); \label{rule:forallR}
  \item if $A\subst{v_i}{t} {\vdash} B$ then $\Forall{x_j} A \subst{v_i}{x_j} {\vdash} B$
  \label{rule:forallL}
  \item if $A \vdash B$, then $A\subst{v_i}{t} \vdash B\subst{v_i}{t}$;\label{rule:term_instantiation}
  \item if $A\subst{v_i}{c} \vdash B\subst{v_i}{c}$, then $A \vdash B$\\($c$ not in $A$ nor $B$).\label{rule:constants}
\end{enumerate}
\end{multicols}

If $A \vdash B$, we say that $B$ follows from $A$ in $\QRC$. 
\end{definition}

In the original presentation, \ref{rule:forallL} had the additional requirement that $t$ be free for $v_i$ in $A$. This is no longer needed since the bound and free variabeles come from different alphabets. The same holds for \ref{rule:term_instantiation} where freeness of $t$ for $v_i$ in $A$ and $B$ is automatically the case.

The logic $\QRC$ comes with adequate relational semantics. Models will be tree-like Kripke models as usual where now the worlds are first order models for the signature. Obviously, judgments like $S(v_i)\models S(v_j)$ depend on the semantic reading of $v_i$ and $v_j$ which shall proceed as usual through assignments $g$ that assign objects $g(v_i), g(v_j)$ to the variables. Definition \ref{definition:QRCSemantics} below is a simplified presentation of the semantics presented in \cite{BorgesJoosten:2023:Escape}.

\begin{definition}\label{definition:QRCSemantics}
Given a $\QRC$ signature $\Sigma = \la c_1,\ldots, c_k, S_0, \ldots, S_l \ra$ with $k,l\geq 0$, a $\QRC^\Sigma$ model $\M$ is a tuple $\la W, R, V\ra$. 
	The set $W$ is a non-empty, finite set that we typically represent as the interval $[1,n]$ so that $W = [ 1, \ldots, n ]$. The relation $R$ on $W$ is transitive, irreflexive  and makes $\la W, R \ra$ into a rooted tree with root $1$. 
	
	The number $m$ is fixed for $\M$ and is the (constant) domain size of each world $i\in [1,n]$. By ${\sf Seq}^{<\omega}[0,m-1]$ we denote the set of finite sequences over $[0,m-1]$ and ${\sf Seq}^{p}[0,m-1]$ denotes the set of sequences of length $p$ over $[0,m-1]$. The valuation $V$ assigns to each world $x$ and predicate symbol $S$ of arity $p$ a collection of $p$-tuples over $[0,m-1]$: the extension of $S$ at world $x$. More formally, if ${\sf Pred}(\Sigma)$ denotes the set of predicate symbols in $\Sigma$, then $V: W\times {\sf Pred}(\Sigma) \to \mathcal{P}\Big({\sf Seq}^{<\omega}[0,m-1]\Big)$ so that, if $S\in{\sf Pred}(\Sigma)$ with the arity of $S$ equal to $p$, then for every $x\in W$, $V(x,S) \subseteq {\sf Seq}^{p}[0,m-1]$ or, equivalently, $V(x,S) \in \mathcal{P}\Big({\sf Seq}^{p}[0,m-1]\Big)$.
	
	 An assignment $g$ is a map from the worlds $W$ and from the free variables $\{v_i\}_{i\in \omega}$ to $[0,m-1]$ assigning for each world $x$ an individual object $g(x,v_i)$ in $[0,m-1]$ to $v_i$. More formally, $g: W\times \{v_i\}_{i\in \omega} \to [0,m-1]$. We extend $g$ to be defined on all $\Sigma$-terms by stipulating 
\begin{equation}\label{equation:ConstantConstants}
g(x,c_i) := i \ \ \mbox{\ for $i\in [1,k]$}.     
\end{equation}
For a free variable $v_i$, two assignments $g$ and $h$ are \emph{$v_i$-alternative}, written $g \xaltern{v_i} h$, if they coincide on all variables other than $v_i$. That is, $g(x,v_j) = h(x,v_j)$ for all $x\in W$ and $j\neq i$.  For $A\in \qlang$ we define $\M, w \Vdash^g A$ ($A$ is true at $w$ under $g$) by induction on $A$ as follows.
  \begin{itemize}

    \item $\M, w \Vdash^g \top$;

    \item $\M, w \Vdash^g S(t_0, \hdots, t_{p-1})$ iff $\la g(w,t_0), \hdots, g(w,t_{p-1}) \ra \in V(w, S)$;

    \item $\M, w \Vdash^g A \land B$ iff both $\M, w \Vdash^g A$ and $\M, w \Vdash^g B$;

    \item $\M, w \Vdash^g \Diamond A$ iff there is a $v \in W$ such that $wRv$ and $\M, v \Vdash^{g} A$;

    \item $\M, w \Vdash^g \Forall{x_i} A$ iff for all assignments $h$ such that $h \xaltern{v_j} g$, we have $\M, w \Vdash^{h} A\subst{x_i}{v_j}$ where $v_j$ is the free variable with lowest index not occurring in $\Forall{x_i} A$.

  \end{itemize}

\end{definition}
In a $\QRC^\Sigma$ model $\M$, each world can be seen as a first-order model for $\Sigma$ with elements $0$ through $m-1$. Then, \eqref{equation:ConstantConstants} tells us that the elements $1,\ldots, k$ are the interpretation of the constants. This is an inessential novelty w.r.t.~\cite{BorgesJoosten:2023:Escape}. We stress that in the context of $\QRC^\Sigma$ models,  numbers can be used both to denote an element of $W$ and to denote an individual object of the constant domain over which the variables range. The context shall always clarify what denotation has to be considered. As usual, we omit mention of $\Sigma$ if $\Sigma$ is arbitrary/irrelevant or clear from the context. We use the following abbreviation:
\[
A\models_{\QRC} B \ \ :\Longleftrightarrow \ \ \forall \M \, \forall\, w{\in}\M \,\forall g \ \Big( \M,w\Vdash^g A \ \Rightarrow \  \M,w\Vdash^g B\Big) .
\]
With this abbreviation, soundness and completeness allow a succinct formulation.

\begin{theorem}\label{theorem:ModalCompletenesssQRCone}
For $A,B \in \qlang$ we have $A\vdash_{\QRC} B \ \Longleftrightarrow \ A\models_{\QRC} B$.
\end{theorem}

\begin{proof}
The theorem has been proven for non-decreasing domains in \cite{BorgesJoosten:2020:QRC1AiML}. Constant domain completeness has been proven in \cite{BorgesJoosten:2023:Escape}. Essentially, the models that we present in Definition \ref{definition:QRCSemantics} can be obtained by enumerating the elements of the constant domain at each world in an order so that the $j+1$-th element in the enumeration will be the interpretation of the constant $c_j$ at each world $i$ ($1\leq j \leq k$ and $1\leq i \leq n$) in the sense of \cite{BorgesJoosten:2023:Escape}. It is easy to check that this is not a problem for how constants $c_j$ and extensions of assignments $g$ are dealt with in \cite{BorgesJoosten:2023:Escape}.

A word of caution is due. Our models exclude the possibility that two different constants are interpreted as the very same element. However, this goes unnoticed since we do not have equality or negation in our language. To provide some more detail, we observe that the soundness theorem of \cite{BorgesJoosten:2023:Escape} reads that
if $\varphi \vdash \psi$, then for any adequate model $\M$, for any world $w \in W$, and for any $w$-assignment $g$:
  \begin{equation*}
    \M, w \Vdash^g \varphi
    \Longrightarrow
    \M, w \Vdash^g \psi
    .
  \end{equation*}
$\QRC^\Sigma$ semantics from Definition~\ref{definition:QRCSemantics} yield particular adequate models in the sense of \cite{BorgesJoosten:2023:Escape} where different constant symbols are interpreted by different objects, to which the soundness can be applied. For the completeness direction, the term model that is constructed in \cite{BorgesJoosten:2023:Escape} does generate a model where all the constants are interpreted by different elements.
\end{proof}

\subsection{Minimal countermodels}\label{section:MinimalCounterModels}
The following lemma can be seen as a model-theoretic formulation that no meta-disjunction can be defined for Reflection Calculus. It can also be seen as the contraposition of the disjunction property.

\begin{lemma}\label{theorem:CombiningModels}
Let $\vdash$ denote provability in either $\RC_1$ or $\QRC$ and, let $A,B,C$ be formulas of \lang or \qlang respectively.
If $A  \nvdash_{\RC_1} B$ and $A  \nvdash_{\RC_1} C$, then there is a tree model $\mathcal M$ with root 1 so that 
$\mathcal M , 1 \Vdash A$, so that $\mathcal M , 1 \nVdash B$ and, $\mathcal M , 1 \nVdash C$. 

Likewise, if $A  \nvdash_{\QRC} B$ and $A  \nvdash_{\QRC} C$, then there is a tree model $\mathcal M$ with root 1 and a valuation $g$ so that 
$\mathcal M , 1 \Vdash^g A$, so that $\mathcal M , 1 \nVdash^g B$ and, $\mathcal M , 1 \nVdash^g C$. 

\end{lemma}

\begin{proof}
If both $A  \nvdash B$ and $A  \nvdash C$, then $A  \nvdash B \land C$ so that the Lemma follows from the modal completeness of $\RC$ or
$\QRC$ respectively.
\end{proof}

This lemma tells us that unprovable formulas can be omitted, which is the main idea of the following definition.

 \begin{definition}\label{definition:MinimalCounterModels}
Let $\vdash$ denote provability in either $\RC_1$ or $\QRC$ and, let $A,B,C$ be formulas of \lang or \qlang respectively. If $A\nvdash B$ we call a tree-model $\mathcal{M}$ with root $x$ a \emph{minimal countermodel} when $\mathcal{M}, x\Vdash A$, when $\mathcal{M}, x\nVdash C$ for every subformula $C$ of $A\wedge B$ so that $A\nvdash C$. In the case of $\QRC$ the valuation $g$ is part of the countermodel and we should replace any occurrence of $\Vdash$ by $\Vdash^g$.
\end{definition}

A direct corollary to Lemma \ref{theorem:CombiningModels} is that minimal countermodels exist.

\begin{theorem}\label{theorem:MinimalCounterModels}
    Let $\vdash$ denote provability in either $\RC_1$ or $\QRC$ and, let $A$ and $B$ be formulas of \lang or \qlang respectively. If $A\nvdash B$, then there is a minimal countermodel $\mathcal{M}$ with root $x$ to $A\nvdash B$. In particular,  $\mathcal{M},x \Vdash A$ and $\mathcal{M},x \nVdash B$ (resp. $\mathcal{M},x \Vdash^g A$ and $\mathcal{M},x \nVdash^g B$). 
\end{theorem}

\begin{proof}
    We start with the observation that $A\nvdash B$, enumerate all the subformulas of $A\wedge B$ and repeatedly apply Lemma \ref{theorem:CombiningModels} until exhausting all subformulas. The resulting model is clearly minimal for $A\nvdash B$.
\end{proof}

\section{Cut-free Reflection Calculi and Applications}

It is quite easy to observe that $\QRC$ does not generate all strictly positive true quantified provability principles. Clearly, $\N \vDash A\fs \to \Diamond_\PA A\fs$ but $A \not\vdash_\QRC \Diamond A$ for any formula $A$. As we shall see, we can however characterize $\TQPL^+(\PA)$ using $\QRC$ via a translation.  To study the translation we shall need cut-free proof systems.

We will thus present cut-free calculi for $\RC_1$ and $\QRC$. The calculi have essentially  been presented in \cite{PeriniJoosten:2026:ModularQRC}. The only difference is that here we require free and bound variables to come from different alphabets. As before, we will write $v_i$ for free variable and $x_i$ for bound variables. Strictly speaking, this will result in different classes $\overline{\lang}$ and $\overline{\qlang}$ of formulas but we will in both cases simply write $\lang$ and $\qlang$ and the context should disambiguate.

\subsection{Cut-free calculi}
The following definition is literally as in \cite{PeriniJoosten:2026:ModularQRC}.
\begin{definition}[The calculus \calc]
\label{def:modular-g1rc1}
The sequents of \calc 
 are $A\implies B$, 
with $A,B\in\lang$. Its deductive rules are those in \Cref{fig:g1rc1-rules}.
\end{definition}

\begin{figure}[H]
\centering
\begin{tabular}{c@{\qquad\qquad}c}
  \AxiomC{}
  \RightLabel{\scriptsize Initial}
  \UnaryInfC{$p\implies p$}
  \DisplayProof
&
  \AxiomC{}
  \RightLabel{\scriptsize $\top\mathcal R$}
  \UnaryInfC{$A\implies\top$}
  \DisplayProof
\\[3ex]
  \AxiomC{$A\implies C$}
  \RightLabel{\scriptsize $\land\mathcal L_1$}
  \UnaryInfC{$A\land B\implies C$}
  \DisplayProof
&
  \AxiomC{$B\implies C$}
  \RightLabel{\scriptsize $\land\mathcal L_2$}
  \UnaryInfC{$A\land B\implies C$}
  \DisplayProof
\\[3ex]
  \AxiomC{$A\implies B$}
  \AxiomC{$A\implies C$}
  \RightLabel{\scriptsize $\land\mathcal R$}
  \BinaryInfC{$A\implies B\land C$}
  \DisplayProof
&
  \AxiomC{$A\implies B$}
  \RightLabel{\scriptsize Nec}
  \UnaryInfC{$\Diamond A\implies\Diamond B$}
  \DisplayProof
\\[3ex]
  \multicolumn{2}{c}{%
    \AxiomC{$A\implies\Diamond B$}
    \RightLabel{\scriptsize $4\mathrm{Nec}$}
    \UnaryInfC{$\Diamond A\implies\Diamond B$}
    \DisplayProof}
\end{tabular}
\caption{Rules of the analytic calculus \calc.}
\label{fig:g1rc1-rules}
\end{figure}
The quantified analytic calculus \qcalc is obtained by adding a left and a right rule for universal quantification to \calc. The version that we give here is as in \cite{PeriniJoosten:2026:ModularQRC} with the sole difference that now free and bound variables come from different alphabats.

\begin{definition}[The calculus \qcalc]
\label{def:modular-g1qrc1}
The calculus \qcalc is obtained from \calc by changing the
language from \lang to \qlang with the bound and free variables coming from different alphabets
and adding the two quantifier rules {\scriptsize $\forall\mathcal L$} and {\scriptsize $\forall\mathcal R$} as displayed in
\Cref{fig:g1qrc1-quantifier-rules}.  All other rules are unchanged, except for initial sequents since the atomic formalas are now different: we add $R(\vec{t})\implies R(\vec{t})$ for any relation $R$ in the language.
\end{definition}

\begin{figure}[H]
\centering
\begin{tabular}{c@{\qquad\qquad}c}
  \AxiomC{$A\subst{x_i}{t}\implies B$}
  \RightLabel{\scriptsize $\forall\mathcal L$}
  \UnaryInfC{$\forall x_i\,A\implies B$}
  \DisplayProof
&
  \AxiomC{$A\implies B\subst{x_i}{v_j}$}
  \RightLabel{\scriptsize $\forall\mathcal R$}
  \UnaryInfC{$A\implies\forall x_i\,B$}
  \DisplayProof
\\[1.2ex]
&
  {\scriptsize $v_j\notin (A\wedge  \forall x_i\,B)$}
\end{tabular}
\caption{Quantifier rules added in the analytic calculus \qcalc.}
\label{fig:g1qrc1-quantifier-rules}
\end{figure}

The variable $v_j$ in the $\forall\mathcal R$ rule is called the \textit{eigenvariable}. The formula that is generated in a rule application is called the \textit{principal formula}. For example, $\forall x_i A$ and $\forall x_i B$ are principal in the $\forall\mathcal L$, $\forall\mathcal R$ rule respectively.  Compared to \cite{PeriniJoosten:2026:ModularQRC}, it is noteworthy that there is no more mention of $t$ being free for $v_i$ in $A$ in the calculus. Also, it is important to note that the restriction $v_i\notin \forall x_i\,B$ is essential in the rule $\forall\mathcal R$. Here is an example of a wrong derivation where we don't require $v_i\notin \forall x_i\,B$.
\begin{center}
  \AxiomC{$R(x_0,x_0)\subst{x_0}{v_0}\implies   R(x_0,x_1)\subst{x_0}{v_0}\subst{x_1}{v_0}$}
  \RightLabel{\scriptsize $\forall\mathcal L$}
  \UnaryInfC{$\forall x_0 R(x_0,x_0)\implies   R(x_0,x_1)\subst{x_0}{v_0}\subst{x_1}{v_0}$}
  \RightLabel{\scriptsize Wrong $\forall\mathcal R$}
  \UnaryInfC{$\forall x_0 R(x_0,x_0)\implies \forall x_1 \, R(x_0,x_1)\subst{x_0}{v_0}$}
  \RightLabel{\scriptsize $\forall\mathcal R$}
  \UnaryInfC{$\forall x_0 R(x_0,x_0)\implies\forall x_0\, \forall x_1 \, R(x_0,x_1)$}
  \DisplayProof
\end{center}
We observe that $R(v_0,v_0) = R(x_0,x_0)\subst{x_0}{v_0}=   R(x_0,x_1)\subst{x_0}{v_0}\subst{x_1}{v_0}$ and obviously, $\forall x_0 R(x_0,x_0)\to\forall x_0\, \forall x_1 \, R(x_0,x_1)$ is not a tautology. The main feature of the calculi \calc and \qcalc is cut-admissibility.

\begin{theorem}\label{theorem:CutAdmissibility}
Cut is an admissible rule for both \calc and \qcalc. That is, for $\vdash$ denoting either derivability in \calc or \qcalc, if $\vdash A\implies C$ and $\vdash C\implies B$, then $\vdash A \implies B$.
\end{theorem}

\begin{proof}
We perform an induction on the \textit{level} of the cut which is defined as the sum of the heights of the derivations for $A\implies C$ and $C\implies B$. 
The proof is presented in full detail in \cite{PeriniJoosten:2026:ModularQRC} for the case where bound and free variables come from the same alphabet. In such a scenario, one has to take care of renaming bound variables in various occasions. This renaming can be done either explicitly throughout the cut-elimination procedure as in \cite{PeriniJoosten:2026:ModularQRCArXivVersion2} or abstractly using a modular approach as in \cite{PeriniJoosten:2026:ModularQRC}.

We showcase here the quantifier case to illustrate how beneficial it is to have bound and free variables coming from different alphabets. 

We only consider the case that $C=\forall x C_0$ and principal on both sides since all other cases are the same as in \cite{PeriniJoosten:2026:ModularQRC}. The premisses to $A\implies \forall x_i C_0$ and $\forall x_i C_0 \implies B$ are 
    \begin{center}
        \AxiomC{$\mathcal{D}_{00}$}\noLine \UnaryInfC{$A\implies C_0\subst{x_i}{v_j}$}\DisplayProof and
    \AxiomC{$\mathcal{D}_{10}$}\noLine \UnaryInfC{$ C_0\subst{x_i}{t} \implies B$}\DisplayProof    
    \end{center}
     respectively for a certain term $t$ and free variable $v_j$. 
The idea is simple: we substitute $t$ for $v_j$ in $\mathcal{D}_{00}$ and apply the inductive hypothesis. Even though we no longer need to take care of terms being free for substitution in a formula, there still is a subtlety we need to deal with: If $t$ is an eigenvariable of $\mathcal{D}_{00}$, we might violate the side-condition of the $\forall\mathcal R$ rule somewhere in $\mathcal{D}_{00}$ when we substitute $t$ for $v_j$ in $\mathcal{D}_{00}$. We can easily prove that in a depth-preserving manner we can transform $\mathcal{D}_{00}$ to avoid the eigenvariable $t$.
\end{proof}

\subsection{The Reflection Lemma}

For $A$ a $\lang$ or $\qlang$ formula, we define $\mdepth(A)$ to be the nested modality depth: $\mdepth(\top) := \mdepth (p) := 0$; $\mdepth(A\wedge B):=\max \{\mdepth(A),\mdepth(B)\}$ and $\mdepth(\Diamond A) = \mdepth(A) +1$.

\begin{definition}
The expression ${\sf R}^n$ denotes $n$ times iterated reflection inductively defined as follows: ${\sf R}^0(A):= A$ and ${\sf R}^{k+1}(A):= A \land \Diamond \Big( {\sf R}^k(A )\Big)$.    

By $\Diamond_B A$ we denote ${\sf R}^n (A)$ where $n$ is the nested modality rank $\mdepth (B)$ of $B$.
\end{definition}

\noindent
We shall prove a series of lemmas about $\mathsf R^{n+1}A$.

\begin{lemma}\label{theorem:RnAImpliesA}
For every \lang or \qlang formula $A$ and every number $n$, the sequent $\mathsf R^n(A)\implies A$ is provable in the corresponding logic $\RC_1$ or $\QRC$.
\end{lemma}

\begin{proof}
    For $n=0$ one derives $A\implies A$ by an easy induction on $A$, see also \cite{PeriniJoosten:2026:ModularQRC}. For $n>0$ via one application of the $\land\mathcal L_1$ rule, we conclude $A \wedge \Diamond \mathsf R^{n-1} A \implies A$ which is identical to $\mathsf R^{n} A \implies A$. 
\end{proof}

The following lemma is one of the main technical tools of this paper. In need for a better name, we call it the \textit{reflection lemma}.
\begin{lemma}\label{theorem:ReflectionLemma}
Let $\vdash$ denote provability in $\calc$ or $\qcalc$ and, let $A,C$ be formulas of $\lang$ or $\qlang$ depending on the reading of $\vdash$.
For all numbers $n$, if $\vdash \mathsf R^{n+1} (A) \implies C$ with 
$\mdepth (C)\leq n$, then $\vdash \mathsf R^{n+1} (A) \implies \Diamond C$.
\end{lemma}

\begin{proof}
By induction on $n$ with a subsidiary induction on the length $d$ of the derivation of $\vdash \mathsf R^{n+1} (A) \implies C$ we prove that, 
\begin{equation}\label{equation:ReflectionEquation}
\mbox{if  $\vdash \mathsf R^{n+1} (A) \implies C$, then $\vdash \mathsf R^{n} (A) \implies C$.}
\end{equation} This is clearly sufficient. If $\vdash \mathsf R^{n} (A) \implies C$, then $ \vdash \Diamond \mathsf R^{n} (A) \implies \Diamond C$ by necessitation and also $\vdash \mathsf R^{n+1} (A) \implies \Diamond C$.

If $d =0$, then $C=\top$ and the result \eqref{equation:ReflectionEquation} is trivial for any number $n$. If the last step in $\vdash \mathsf R^{n+1} (A) \implies C$ had been the $\land\mathcal R$ rule, we apply the inductive hypothesis twice and obtain the result by applying the $\land\mathcal R$ rule again. The $\forall\mathcal R$ rule goes similarly with a single call to the inductive hypothesis.

The other possibility is that the last step has been a $\land\mathcal L$ rule, so we have $A \implies C$ or $\Diamond ( \mathsf R^{n} A) \implies C$ as the premise since $\mathsf R^{n+1}A = A \wedge \Diamond ( \mathsf R^{n} A)$. In the case where $\vdash A \implies C$ we conclude $\vdash \mathsf R^n A \implies C$ from $\vdash \mathsf R^n A \implies A$ (Lemma \ref{theorem:RnAImpliesA})  and an application of Cut (Theorem \ref{theorem:CutAdmissibility}). 

The remaining possibility is that $\vdash \Diamond ( \mathsf R^{n} A) \implies C$. We now prove for this specific case by induction on the length $d'$ of the derivation of $\Diamond ( \mathsf R^{n} A) \implies C$ that 
\begin{equation}\label{equation:finalCaseReflectionLemma}
    \vdash \mathsf R^{n} A \implies C.
\end{equation} 

Again, $C=\top$ is trivial and the rules on the right ($\land\mathcal R$ or $\forall\mathcal R$) follow directly from the inductive hypothesis. There are two remaining cases for the last rule in the derivation of $\Diamond ( \mathsf R^{n} A) \implies C$: Nec and $4\mathrm{Nec}$. In both cases, we must have that $C= \Diamond C_0$ for some $C_0$. If the last rule had been $4\mathrm{Nec}$, the premise was $\vdash \mathsf R^nA \implies \Diamond C_0$ which is exactly what we needed to prove. 

The remaining case is when the last rule had been $\mathrm{Nec}$ so that the premise was $\vdash \mathsf R^nA \implies  C_0$. In case $n=0$ we are in the situation that $\vdash A \implies C_0$ so that, by necessitation $\vdash \Diamond A \implies \Diamond C_0$ whence $\mathsf R^1A \implies C$ by a $\land\mathcal L_2$ rule. Thus, we are left with the final case that $n>0$ and $\vdash \mathsf R^n A \implies C_0$. Since $\mdepth(\Diamond C_0)\leq n$ we have that $\mdepth (C_0)\leq (n{-}1)$. We now apply the inductive hypothesis on $n$ to conclude $\vdash \mathsf R^{n-1} A \implies C_0$ from the fact that $\vdash \mathsf R^n A \implies C_0$. From $\vdash \mathsf R^{n-1} A \implies C_0$ we obtain via necessitation that $\vdash \Diamond \mathsf R^{n-1} A \implies \Diamond C_0$ on which we apply the $\land\mathcal L_2$ rule to conclude $\vdash \mathsf R^{n} A \implies \Diamond C_0$ which is \eqref{equation:finalCaseReflectionLemma} which was to be shown.
\end{proof}

It is curious to observe how the proof of Lemma \ref{theorem:ReflectionLemma} for \qcalc only differs from the \calc proof by considering an additional case. In the next subsection, we include a sketch of a semantic argument for Lemma \ref{theorem:ReflectionLemma}. Generalizing that argument to the quantified setting would require a substantial amount of effort.

\subsection{A proof via bisimulation}

In this subsection we show a proof of the Reflection lemma by applying bisimulation reasoning to a semantic characterisation of $\RC_1$ derivation introduced by Beklemishev. More concretely, we present a suitable class of treelike models (the \textit{canonical trees}) from \cite{Beklemishev:2014:PositiveLogicsUniformReflection}) such that derivation in $\RC_1$ can be characterized by being true in the root of these trees.

\begin{definition}[Canonical tree model, \cite{Beklemishev:2014:PositiveLogicsUniformReflection}]\label{def:canonicaltree}
The canonical tree model for $A \in \lang$, denoted by $T [A]$, is a rooted treelike transitive Kripke model inductively defined over the structure of $A$ as follows (taking transitive closure where needed):
\begin{itemize}
    \item If $A$ is a variable $p$, then $T[A]$ is a one-point model with the empty relation, and the only variable true at that world is $p$ itself.
    \item If $A$ is $\top$, then $T[A]$ is a one-point model with the empty relation and no variable true at that world.
    \item 
    If $A = B \wedge C$ then $T[A]$ is obtained from the disjoint union of the models $T[B]$ and $T[C]$ by identifying the roots. We declare any variable $p$ true at the root of $T[A]$ iff it is true at the root of either $T[B]$ or $T[C]$. The valuation at the other points is inherited from the trees they come from.
    \item 
    If $A = \Diamond B$ then $T[A]$ is obtained from $T[B]$ by adding a new root $r$ (where all variables are false), from which the root of $T[B]$ is $R$-accessible.
\end{itemize}

We write $T[A] \Vdash B$ if $B$ is true at the root of $T[A]$, that is $T[A], r \Vdash B$. 
\end{definition}

The key result which characterizes $\RC_1$ derivations in terms of being true in the root of canonical trees is the following theorem from \cite{Beklemishev:2014:PositiveLogicsUniformReflection}. 

\begin{theorem}
\label{thBeklemishev}
$A \vdash_{\RC_1} B$ iff $T[A] \Vdash B$. 
\end{theorem}

The proof of the Reflection lemma proceeds by showing that the roots of the canonical trees of the $R$-formulas are $n$-bisimilar, as stated in the following proposition.

\begin{proposition} 
\label{BisimilarRoots}
Let $A \in \lang$ be given, and write $T_i:=T[\mathsf R^i(A)]$ with root $r_i$. Then $r_i$ and $r_j$ are $n$-bisimilar whenever $i,j\geq n$.
\end{proposition}
\begin{proof}
    We proceed by induction on $n$.

    For $n=0$, all $r_i$ have the same label.

    By~\Cref{def:canonicaltree}, the submodels generated by the successors of $r_i$ are (up to isomorphism), $\{T_0[x]:x\in W_0\setminus\{r_0\}\}\cup\{T_k:k<i\}$, where $W_0$ is the set of possible worlds of $T_0$ and $T_0[x]$ is its subtree generated by $x$.

    Let our claim holds for $n$ and, by symmetry, let us consider $i\geq j\geq n+1$. Since every subtree for $r_j$ is accessible from $r_i$, we can match $T_k$ with $T_{j-1}$ for $j\leq k < i$, for $r_k$ and $r_{j-1}$ are $n$-bisimilar by inductive hypothesis.
\end{proof}

It is folklore that worlds being $n$-bisimilar make true the same formulas whose modal depth is at most $n$, as recalled by the following lemma.

\begin{lemma}
\label{lemmaBisim}
For $\mathcal{M}$ and $\mathcal{N}$ relational models such that $x \in \mathcal{M}$ and $y \in \mathcal{N}$. If $x$ and $y$ are $n$-bisimilar, then, for any $B\in\lang$, if $\mdepth(B)\leq n$, we have that $\mathcal{M},x \Vdash B$ iff $\mathcal{N},y \Vdash B$
\end{lemma}

We can now  the proof of the Reflection lemma via bisimulation.

\begin{proof}[Proof of Theorem \ref{theorem:ReflectionLemma}]

Let $\mathsf R^{n+1}(A)\vdash_{\RC_1} C$ and $\mdepth(C)\le n$. By~\Cref{thBeklemishev} we have $T_{n+1}\Vdash C$, hence, by~\Cref{BisimilarRoots} and Lemma~\ref{lemmaBisim}, we get $T_n\Vdash C$. Since $r_{n+1}$ has a successor generating a copy of $T_n$, we have $T_{n+1}\Vdash\Diamond C$, to which we apply~\Cref{thBeklemishev} again to conclude $\mathsf R^{n+1}(A)\vdash_{\RC_1}\Diamond C$.
\end{proof}

We notice that the modal depth bound in~\Cref{theorem:ReflectionLemma} is optimal in both reflection calculi under consideration: for every $n\geq 0$, there are formulas $A$ and $C$ with $\mdepth(C)=n+1$ such that $\mathsf R^{n+1}(A)\vdash C$ and $\mathsf R^{n+1}(A)\nvdash\Diamond C$. Indeed, if we consider $A:=\top$ and $C:=\Diamond^{n+1}\top$, we have that $\Diamond^k\top$ and $\mathsf R^k(\top)$ are interderivable for any $k\in\mathbb N$, so that $\mathsf R^{n+1}(\top)\vdash C$; however, we see that $\mathsf R^{n+1}(\top)\nvdash\Diamond C$ by considering the frame $\langle\{0,\ldots,n+1\},<\rangle$.

\section{The strictly positive fragment of true provability logic}\label{section:TPLandTRL}

For our arithmetical completeness proof, we will strongly lean on classical results by Solovay on the arithmetical completeness of $\gl$. Solovay, in his seminal paper \cite{Solovay:1976} embedded Kripke models in arithmetic in the sense of the following two lemmas. We refer the reader to \cite{Solovay:1976, Boolos:1993:LogicOfProvability} for the construction of such sentences $\lambda_i$.

\begin{lemma}\label{theorem:SolovayEmbeddingFrame}
Let $T = \la W,R\ra$ be a tree-like Kripke frame with domain $W = \{ 0, \ldots n\}$ and with root $0$. There exist sentences $\{ \lambda_i\}_{i\in \{ 0,\ldots n\}}$ of arithmetic with the following properties.
\begin{enumerate}
    \item 
    $\mathbb{N}\models \lambda_0$;
    \item 
    $\PA \vdash \lambda_0 \vee \ldots \vee \lambda_n$;
    \item 
    $\PA \vdash \lambda_i \to \neg \lambda_j$ for $i\neq j$;
    \item
    For all $i,j\in \{0, \ldots,n\}$, if $iRj$, then $\PA \vdash \lambda_i \to \Diamond_{\PA} \lambda_j$;
\item
    For all $i\in \{1, \ldots,n\}$, $\PA \vdash \lambda_i \to \Box_\PA \big( \gnum{\bigvee_{iRj}\lambda_j}\big)$.
\end{enumerate}
\end{lemma}
This lemma expresses that the $\lambda_i$ sentences reflect the relational structure of the Kripke frame. The $\lambda_i$ sentences can also be used to reflect truth at a world in the Kripke model in the sense of the following lemma.

\begin{lemma}\label{theorem:SolovayEmbeddingModel}
Let $T = \la W,R,V\ra$ be a tree-like Kripke model with domain $W = \{ 0, \ldots n\}$ and with root $0$. Let $\{ \lambda_i\}_{i\in \{ 0,\ldots n\}}$ be the corresponding sentences in the sense of Lemma \ref{theorem:SolovayEmbeddingFrame}. With the arithmetical realization $\cdot\fs$ defined as $p\fs := \bigvee_{i\Vdash p}\lambda_i$ the following can be proven for $k\in [1,n]$:
\begin{enumerate}
    \item 
    $T, k\Vdash C \ \Longrightarrow \  \PA \vdash \lambda_k \to C\fs$;
    \item 
    $   T,  k\nVdash C \ \Longrightarrow \  \PA \vdash \lambda_k \to \neg C\fs$.
\end{enumerate}
\end{lemma}

With these lemmas, we can prove the arithmetical completeness for $\TQPLmodels$. For reasons of exposition, we will first deal with the propositional logic case. Let us recall that in the propositional context, $A\TQPLmodels B$ is shorthand for $\la A,B \ra \in \TPL^+(\PA)$.

\begin{theorem}\label{theorem:TrueStrictlyPositiveFragmentProvabilityLogic}
For $A,B \in \lang$ 
\[
A\TQPLmodels B \  \iff \  \Diamond_B A \vdash_{\RC_1} B.
\]
\end{theorem}

\begin{proof}
We will write $\vdash$ instead of $\vdash_{\RC_1}$ in this proof. From right to left is easy.
If $\Diamond_B A \vdash B$, by Dashkov's theorem -- Theorem \ref{theorem:Dashkov} -- for any $\fs$ we see that  $\PA \vdash (\Diamond_B A)\fsPA \to B\fsPA$ whence $\mathbb{N} \models (\Diamond_B A)\fsPA \to B\fsPA$. Clearly, $\mathbb{N}\models \theta \to \Diamond_\PA \theta$ for any formula $\theta$ so that in particular $\mathbb{N}\models A\fsPA \to (\Diamond_B A)\fsPA$. Consequently, $\mathbb{N}\models A\fsPA \to B\fsPA$.

We will prove the other direction by contraposition. Thus, we assume that $ \Diamond_B A \nvdash B$ and we need to find a $\fs$ so that $\mathbb N \models \neg(A\to B)\fs$. Let $\mathcal M$ with domain $[1, \ldots, n]$ for some $n$ with root $1$ be a minimal countermodel to $\Diamond_B A \nvdash B$ as guaranteed by Theorem \ref{theorem:MinimalCounterModels}. In particular $\mathcal M , 1 \Vdash  \Diamond_B A$ and $\mathcal M , 1 \nVdash B$. As in the usual Solovay construction, we add a new world $0$ to the domain of $\mathcal{M}$ where $0$ is a copy of world $1$ valuation-wise and, we place the new world $0$ under all of $[1, \ldots,n]$ with the $R$ relation. We assign to each $i$ in $[0, \ldots,n]$ a $\PA$-sentence $\lambda_i$ given by Lemma \ref{theorem:SolovayEmbeddingFrame} and fix an interpretation $\fs$ via $p\fs := \bigvee_{i\Vdash p}\lambda_i$ so that we can later invoke Lemma \ref{theorem:SolovayEmbeddingModel}.

By an easy induction we will prove that for all $C$ which is a sub-formula of $A\land B$ we have
\begin{equation}\label{positiveTruthLemma}
\mathcal M , 1 \Vdash C \ \  \ \ \implies  \ \  \ \ \PA \vdash \lambda_0 \to C\fs 
\end{equation}
and, also
\begin{equation}\label{negativeTruthLemma}
\mathcal M , 1 \nVdash C \ \  \ \ \implies  \ \  \ \ \PA \vdash \lambda_0 \to \neg C\fs .
\end{equation}
This will surely be sufficient to prove our theorem since $\mathbb N \models \lambda_0$, since $\mathcal M , 1 \Vdash A$ and, since  $\mathcal M , 1 \nVdash B$.
\medskip

The base cases in our induction to prove \eqref{positiveTruthLemma} and \eqref{negativeTruthLemma} are very easy and likewise for conjunction. The only non-trivial case is $\Diamond$.
Solovay could deal with this case by assuring $\Box C\to C$ to hold in $1$ for sufficiently many formulas $C$. In our logic, the diamond is primitive so we would have to guarantee $C\to \Diamond C$ for sufficiently many $C$. As we do not have implication in our language, we cannot express $C\to \Diamond C$ and the best we can get is $C\Vdash \Diamond C$ for sufficiently many $C$. To have $C\Vdash \Diamond C$ for sufficiently many $C$, we restrict to subformulas of $A \wedge B$ and work with a minimal countermodel.

So we focus on the case that $C=\Diamond C_0$. As it turns out, \eqref{positiveTruthLemma} is quite easy. If $1\Vdash \Diamond C_0$ by Lemma \ref{theorem:SolovayEmbeddingModel} we know that $\PA \vdash \lambda_1 \to \Diamond_\PA C_0^*$ whence also $\PA \vdash \Diamond_\PA \lambda_1 \to \Diamond_\PA \Diamond_\PA C_0^*$. Since $\PA \vdash \lambda_0 \to \Diamond_\PA \lambda_1$ and since $\PA \vdash \Diamond_\PA \Diamond_\PA C_0^* \to \Diamond_\PA  C_0^*$, we conclude $\PA \vdash \lambda_0\to \Diamond_\PA  C_0^*$ as was to be shown.

To conclude the proof, we will show \eqref{negativeTruthLemma} for the case $C=\Diamond C_0$ assuming $1\nVdash \Diamond C_0$. We claim that $\Diamond_B A \nvdash C_0$ reasoning by contradiction. So, suppose $\Diamond_B A\vdash C_0$. Since $\Diamond C_0$ is a subformula of $A\wedge B$, we can invoke Lemma \ref{theorem:ReflectionLemma} to conclude $\Diamond_B A\vdash \Diamond C_0$. Then, by the soundness w.r.t.~relational semantics, and since $1\Vdash \Diamond_B A$ we would get $1\Vdash \Diamond C_0$ which is not the case. Thus, our claim holds true and $\Diamond_B \nvdash C_0$. 

In virtue of this claim and since $T$ was a minimal countermodel (recall Definition \ref{definition:MinimalCounterModels}) to $\Diamond_B A\nvdash B$ we may conclude $1\nVdash C_0$. We can apply the induction hypothesis to conclude $\PA \vdash \lambda_0 \to \neg C_0^*$. Since $1\nVdash \Diamond C_0$, for all of $k\in (1,n]$ we have $k\nVdash C_0$ so that by Lemma \ref{theorem:SolovayEmbeddingModel} we have $\PA \vdash \lambda_k \to \neg C_0^*$. Taking all these observations together, we have that $\PA \vdash \lambda_i \to \neg C^*_0$ for any $i\in [0,n]$. Since $\PA \vdash \lambda_0 \vee \ldots \vee\lambda_n$ (again, Lemma \ref{theorem:SolovayEmbeddingFrame}) we may conclude $\PA \vdash \neg C_0^*$ and by Necessitation $\PA \vdash \Box_\PA \neg C_0^*$. By weakening we obtain $\PA \vdash \lambda_0 \to \Box_\PA \neg C_0^*$ which is the same as $\PA \vdash \lambda_0 \to \neg (\Diamond C_0)^*$ which concludes the proof.
\end{proof}

Now that we have determined a fragment of quantified provability logic in Theorem \ref{theorem:TrueStrictlyPositiveFragmentProvabilityLogic} we can draw some nice corollaries.

\begin{corollary}
For $A,B\in \lang$, we have
\begin{equation}\label{equation:DicksConjecture}
    \gl \vdash \Diamond_B A \to B \ \ \Longleftrightarrow \ \ \gl \vdash 
\Big( \bigwedge_{\Box C \in (A\to B)} \Box C \to C\Big)\ \to (A\to B)  .
\end{equation}
\end{corollary}

\begin{proof}
By Theorems~\ref{thm:PL} and~\ref{theorem:Dashkov}, the left side is equivalent to $\Diamond_B A\vdash_{\RC_1}B$. By Theorem~\ref{theorem:TrueStrictlyPositiveFragmentProvabilityLogic} this is equivalent to $A\TQPLmodels B$. Then we apply Theorem~\ref{theorem:SolovayGLS} to $A\rightarrow B$.
\end{proof}
It is a natural question whether  \eqref{equation:DicksConjecture} holds more generally; In particular, does it hold for $A,B \in \Lb$? The answer in negative: for, if we extend the notation $\Diamond_B A$ by the same depth convention, we may simply take $A:=\Box p$ and $B:=p$ to have the right-hand side of~(\ref{equation:DicksConjecture}) hold by reflection in $\gls$, while the left-hand side would give $\gl\vdash\Box p\rightarrow p$, which is refuted by considering a dead-end world falsifying $p$.

We can get a more syntactical characterization of $\TRL(\PA)$ through the following definition.

\begin{definition}
    Let $\vdash_{\RCS_1}$ be the least relation containing all $\RC_1$-derivable pairs and all pairs $F\vdash_{\RCS_1}\Diamond F$, closed under cut and right conjunction. The modal monotonicity rule of $\RC_1$ is used only within the base calculus.
\end{definition}

\begin{corollary}\label{theorem:syntacticalTRL(PA)}
For $A,B \in \lang$
\[
A \vdash_{\RCS_1} B \ \ \Longleftrightarrow \ \ A\models_{\mathbb{N}} B.
\]
\end{corollary}
\begin{proof}
The left to right direction is easy by the arithmetical soundness of $\RC_1$ and the fact that the new axiom is arithmetically valid: $\mathbb{N}\models A\fs \to \Diamond_\PA A\fs$. For the other direction, we use Theorem \ref{theorem:TrueStrictlyPositiveFragmentProvabilityLogic}. Thus, we assume $\Diamond_B A \vdash_{\RC_1} B$ whence also $\Diamond_B A \vdash_{\RCS} B$. Clearly, $A \vdash_{\RCS_1} \Diamond_B A$ by repeatedly applying the new axiom scheme $A\vdash_{\RCS_1}\Diamond A$. The result follows by the cut rule.
\end{proof}

Notice that the restriction on monotonicity matters, for we have $p\vdash_{\RCS_1}p\wedge\Diamond p$, but $\Diamond p\not\vDash_{\mathbb N}\Diamond(p\wedge\Diamond p)$.

We observe that it is likely that adding the axiom $p\implies \Diamond p$ to \calc will yield a weaker system since it is not clear how to derive $(p\wedge q)\implies \Diamond (p\wedge q)$ in such a system. Also, it is not clear if $\RCS$ allows cut-elimination. 

Corollary \ref{theorem:syntacticalTRL(PA)} can be casted in a purely modal way. As usual, by $\gls^+$ we denote the pairs $\la A,B \ra$ with $A,B \in \lang$ so that $\gls \vdash (A \to B)$.

\begin{theorem}
$\gls^+ = \RCS_1$.
\end{theorem}

The following theorem, Theorem \ref{theorem:TRLofPA}, characterizes the true reflection logic of Peano arithmetic and similar theories. It is a simple corollary to results exposed in \cite{BorgesJoosten:2023:Escape}. However, at the time, the authors did not include it in that paper since the main interest was of course in $\QPL^+(\PA)$. At the time, the authors only had the conjecture that $\QPL^+(\PA)$ would be as in Theorem \ref{theorem:TrueStrictlyPositiveFragmentQuantifiedProvabilityLogic} but no proof.

\begin{theorem}\label{theorem:TRLofPA}
$\TRL(\PA) = \RC_1$.
\end{theorem}

\begin{proof}
To be precise, we need to prove $\la A,B\ra \in \TRL(\PA) \Leftrightarrow A\vdash_{\RC_1} B$. If $A\vdash_{\RC_1} B$, by Dashkov's theorem, Theorem \ref{theorem:Dashkov}, $\la A,B\ra \in \RL (\PA)$. That is, $\Forall{\cdot\is} \PA \vdash \Forall{\theta} (\Box_{B\isPA} \theta \to \Box_{A\isPA}\theta)$ whence, by soundness of $\PA$ also $\Forall{\cdot\is} \mathbb{N} \vDash \Forall{\theta} (\Box_{B\isPA} \theta \to \Box_{A\isPA}\theta)$ hence $\la A,B\ra \in \TRL (\PA)$.

Conversely, if $A\nvdash_{\RC_1} B$, again by Dashkov's theorem, $\la A,B \ra \notin \PLSP (\PA)$ so that for some particular $\ofs$ we have $\PA \nvdash (A\ofsPA \to B\ofsPA)$. Consequently, from \eqref{equation:definitionOfProvabilityPredicate} we get  $\mathbb{N} \nvDash \Box_\PA (A\ofsPA \to B\ofsPA)$. In particular, by taking $\theta = B\ofsPA$ we see 
\begin{equation}\label{equation:deEne}
    \mathbb{N} \nvDash \Forall{\theta} (\Box_{B\ofsPA} \theta \to \Box_{A\ofsPA}\theta).
\end{equation}

Let $\pi(u)$ be an elementary formula that defines the axiom set of $\PA$ so that $\pi(u)$ only holds true for Gödel numbers of axioms of $\PA$.
We define $\cdot\ois$ such that $p\ois := \pi(u) \lor (u = \gnum{p\ofsPA})$.  Via a simple induction on an $\RC_1$ formula $C$ we can now prove (see \cite{BorgesJoosten:2023:Escape}, Lemma 8.8) that 
\begin{equation}\label{equation:deAndere}
    \PA \vdash
      \Forall{\theta}  (
        \Box_{C\oisPA} \theta \leftrightarrow \Box_\PA (C\ofsPA \to \theta)
      )
\end{equation}
  where $\theta$ is (the Gödel number of) a closed formula in the language of $\PA$.
Combining \eqref{equation:deEne}
and \eqref{equation:deAndere} we conclude
$\mathbb{N} \nvDash \Forall{\theta} (\Box_{B\oisPA} \theta \to \Box_{A\oisPA}\theta)$ so that $\la A,B\ra \notin \TRL(\PA)$ which was what we needed to prove.
\end{proof}

\section{The strictly positive fragment of true quantified provability logic}\label{section:TQPLandTQRL}

It was already known that moving from a logic to its strictly positive fragment often implies a drop in computational complexity of the corresponding decision problem for provability. However, until recently these drops being genuine or not always depended on complexity theoretical assumptions. In \cite{BorgesJoosten:2023:Escape} it was shown that for quantified provability logic of theories like $\PA$ the drop was genuine: from $\Pi^0_2$-complete to decidable. Theorem \ref{theorem:TrueStrictlyPositiveFragmentProvabilityLogic} now provides an even more radical drop.

We will make extensive use of Solovay's embedding lemma, Lemma \ref{theorem:SolovayEmbeddingFrame}, again. The $\lambda_i$ Solovay sentences will be combined with the predicates of $\Sigma$ in the following lemma that essentially comes from \cite{BorgesJoosten:2023:Escape}. 

\begin{lemma}\label{theorem:QuantifiedSolovayEmbeddingModel}
Let $\M = \la W,R,V\ra$ be a tree-like $\QRC$ model with domain $W = \{ 0, \ldots n\}$ and with root $0$. Let $m$ be the domain size of our constant domain model $\M$ and let $\{ \lambda_i\}_{i\in \{ 0,\ldots n\}}$ be the corresponding Solovay sentences in the sense of Lemma \ref{theorem:SolovayEmbeddingFrame}. We recall that free variables $v_k$ in the modal signature will correspond to the free variables $y_k$ on the arithmetical side. Likewise, a constant $c_k$ in the modal signature will correspond to $z_k$. For $S$ a $p$-ary predicate we define the arithmetical realization $\cdot\ofs$ as 
  \begin{gather*}
    S(\vec{t})\ofs :=
    \bigvee_{i \leq n} \Lambda_i \text{, where}\\
\Lambda_i:=\Big(\lambda_i \land \Phi^{S(\vec{t})}_i \Big) \text{, and}\\
    \Phi_i^{S(\vec{t})} := 
          \bigvee_{\la a_0, \hdots, a_{p-1} \ra \in V(i,S)}
\ \           \bigwedge_{l < p} \Big(
            \overline{a_l} = 
              \begin{cases}
                y_k \umod m &\text{if } t_l = v_k\\
                z_k \umod m &\text{if } t_l = c_k 
              \end{cases}
          \Big)      
  \end{gather*}
where $p$ is the arity of $S$ and $\vec{t}=\la t_0 , \ldots ,t_{p-1}\ra$ terms.

  Let $C$ be a $\QRC$ formula with free variables $\vec v = v_0, \hdots, v_{r-1}$ and constants $\vec c = c_0, \hdots, c_{r'-1}$. Then, for any sound arithmetical theory $T$ containing elementary arithmetic and $\Sigma_1$-collection and any assignment $g$:
  \begin{enumerate}
  \item
  $    \M, i \Vdash^g C
    \Longrightarrow
    T \vdash \lambda_i \to
      C\ofsT
        \subst{\vec y}{\vec{\overline{g(v)}}}
        \subst{\vec z_j}{\vec{\overline{j}}} \ \ \mbox{for any world $0\leq i \leq n$}$
    ;
    \item
    $    \M, i \not\Vdash^g C
    \Longrightarrow
    T \vdash \lambda_i \to
      \neg C\ofsT
        \subst{\vec y}{\vec{\overline{g(v)}}}
        \subst{\vec z_j}{\vec{\overline{j}}}
         \ \ \mbox{for any world $0 < i \leq n$}$.
\item \label{theorem:QuantifiedSolovayEmbeddingModel:ItemQuantificationEquivalentToBounded}
$T \vdash \forall x_i \ C\ofsT \leftrightarrow \forall \, x_i{<}m \ C\ofsT$
         
  \end{enumerate}
\end{lemma}
The lemma holds in particular for $T=\PA$ and we can now prove our main theorem. Let us recall that $A\TQPLmodels B$ is in this context shorthand for $\la A,B \ra \in \TQPL^+(\PA)$.

\begin{theorem}\label{theorem:TrueStrictlyPositiveFragmentQuantifiedProvabilityLogic}
For $A,B \in \qlang$ 
\[
A\TQPLmodels B \  \iff \  \Diamond_B A \vdash_\QRC B.
\]
\end{theorem}

\begin{proof}
We closely follow the proof of Theorem \ref{theorem:TrueStrictlyPositiveFragmentProvabilityLogic}. Again, the right to left implication is easy. For the other direction, we assume  $\Diamond_B A \nvdash B$ and fix a $\QRC$ tree model $\M = \la [1,n], R, V\ra$ that is minimal in the sense of Definition~\ref{definition:MinimalCounterModels} and we fix an assignment $g$ so that $\M , 1\Vdash^g \Diamond_B A$ and $\M, 1\nVdash^g B$. 

Again, we put a world $0$ under $\M$ with $0Rj$ for all $1\leq j\leq n$. We now define $V(0,S) := V(1,S)$ for all relation symbols $S$ in the signature and consider the corresponding arithmetization $\cdot \ofsPA$ from Lemma \ref{theorem:QuantifiedSolovayEmbeddingModel}.

As before, by induction we will prove that for any $C$ that is a sub-formula of $A\land B$ we have for any assignment $h$
\begin{equation}\label{positiveTruthLemmaQuantified}
\mathcal M , 1 \Vdash^h C \ \  \ \ \implies  \ \  \ \ \PA \vdash \lambda_0 \to C\ofsPA \subst{\vec y}{\vec{\overline{h(v)}}}
        \subst{\vec z_j}{\vec{\overline{j}}} 
\end{equation}
and, 
\begin{equation}\label{negativeTruthLemmaQuantified}
\mathcal M , 1 \nVdash^h C \ \  \ \ \implies  \ \  \ \ \PA \vdash \lambda_0 \to \neg C\ofsPA \subst{\vec y}{\vec{\overline{h(v)}}}
        \subst{\vec z_j}{\vec{\overline{j}}} .
\end{equation}
Again, this suffices to prove the theorem since $\mathbb N \models \lambda_0$, since $\mathcal M , 1 \Vdash^g A$ and, since  $\mathcal M , 1 \nVdash^g B$. The only different cases in the proof are the atomic formulas $S(\vec{t})$ and the case of universal quantification. The atomic case follows easily since we defined $V(0,S) = V(1,S)$. If $1\Vdash^h S(t_0, \ldots, t_{p-1})$, then by definition $\la h(t_0), \ldots, h(t_{p-1}) \ra \in V(1,S)$ and since we defined $V(0,S) = V(1,S)$ also $\la h(t_0), \ldots, h(t_{p-1}) \ra \in V(0,S)$. Consequently, 
$\la h(t_0), \ldots, h(t_{p-1}) \ra$ is one of the disjuncts in $\Phi_0^{S(\vec{t})}$ whence, since $\PA \vdash \lambda_0 \to \lambda_0$, also $\PA \vdash \lambda_0 \to S(\vec{t})\ofs \subst{\vec y}{\vec{\overline{h(v)}}}
        \subst{\vec z_j}{\vec{\overline{j}}}$. 
        
The case when $1\nVdash^h S(\vec{t})$ goes similar yet is slightly simpler. Here, $\la h(t_0), \ldots, h(t_{p-1}) \ra$ is not among the disjuncts in $\Phi_0^{S(\vec{t})}$ so that each disjunct is provably equivalent to $\bot$ so the entire disjunction is equivalent to $\bot$. We observe that if the disjunction were empty, then by convention the disjunction is equivalent to $\bot$. The arithmetical translation of $\bot$ is $0=1$ and $\PA \vdash \neg (0=1)$ whence 
$\PA \vdash \lambda_0 \to \neg S(\vec{t})\ofs \subst{\vec y}{\vec{\overline{h(v)}}}
        \subst{\vec z_j}{\vec{\overline{j}}}$.

It is remarkable that the cases of conjunction and of $\Diamond$ follow the proof of Theorem \ref{theorem:TrueStrictlyPositiveFragmentProvabilityLogic}. We emphasize that the imported results (Theorem \ref{theorem:MinimalCounterModels} and Lemma \ref{theorem:ReflectionLemma}) hold for both $\RC_1$ and $\QRC$.

To conclude the proof, we focus on the case $C = \forall x_i C_0$. If $1\Vdash^h \forall x_i C_0$, then $1\Vdash^f C_0\subst{x_i}{v_j}$ for every $h \xaltern{v_j} f$ where $v_j$ is the first free variable that does not occur in $\forall x_i C_0$. For $0\leq l < m$, let $f_l$ be as $h$ (possibly) except for $f_l(v_j) :=l$. By using the inductive hypothesis $m$ times we get 
\[
\PA \vdash \lambda_0 \to C_0\ofsPA \subst{\vec y}{\vec{\overline{f_l(v)}}}
        \subst{\vec z_k}{\vec{\overline{k}}} 
\]
for each $l\in[0,m-1]$. Consequently, 
\[
\PA \vdash \lambda_0 \to \forall \, x_i{<}m\ C_0\ofsPA \subst{\vec y}{\vec{\overline{h(v)}}}
        \subst{\vec z_k}{\vec{\overline{k}}} 
\]
Since all variables occur modulo $m$ in $E\ofsPA$ as expressed by Item \ref{theorem:QuantifiedSolovayEmbeddingModel:ItemQuantificationEquivalentToBounded} of \ref{theorem:QuantifiedSolovayEmbeddingModel} it easily follows (see also \cite{BorgesJoosten:2023:Escape}, Lemma 8.4) that for any $E\in \qlang$, $\PA \vdash \forall x_i \ E\ofsPA \leftrightarrow \forall \, x_i{<}m \ E\ofsPA$ so that
\[
\PA \vdash \lambda_0 \to \forall \, x_i\ C_0\ofsPA \subst{\vec y}{\vec{\overline{h(v)}}}
        \subst{\vec z_k}{\vec{\overline{k}}} 
\]
as was to be shown. 

The implication \eqref{negativeTruthLemmaQuantified} goes similar but is simpler. \end{proof}

We can formulate some easy corollaries to our main theorem.

\begin{corollary}
Whereas the true quantified provability logic of $\PA$ is $\Pi^0_1$-complete in the set of true arithmetic, its strictly positive fragment is decidable bounded by the class $\mathsf{NP}$.
\end{corollary}

As in the propositional case, we can get a direct syntactic characterization of $\TQPL^+(\PA)$ rather than the mere reduction from Theorem \ref{theorem:TrueStrictlyPositiveFragmentQuantifiedProvabilityLogic}.

\begin{definition}
    Let $\vdash_{\QRCS_1}$ be the least relation containing all $\QRC$-derivable pairs and all pairs $F\vdash_{\QRCS_1}\Diamond F$ for $F\in\qlang$, closed under cut and right conjunction. The rules of $\QRC$ are used within the base calculus.
\end{definition}

\begin{corollary}\label{theorem:syntacticalTQRL(PA)}
For $A,B \in \qlang$
\[
A \vdash_{\QRCS_1} B \ \ \Longleftrightarrow \ \ A\models_{\mathbb{N}} B.
\]
\end{corollary}
\begin{proof}
The left to right direction is easy by the arithmetical soundness of $\QRC$ and the fact that the new axiom is arithmetically valid: $\mathbb{N}\models
\forall \vec{y}, \vec{z} \big(A\fs \to \Diamond_\PA A\fs\big)$. 

For the other direction, we use Theorem \ref{theorem:TrueStrictlyPositiveFragmentQuantifiedProvabilityLogic}. Thus, we assume $\Diamond_B A \vdash_{\QRC} B$ whence also $\Diamond_B A \vdash_{\QRCS_1} B$. Clearly, $A \vdash_{\RCS_1} \Diamond_B A$ by repeatedly applying the new axiom scheme $A\vdash_{\RCS_1}\Diamond A$. The result follows by the cut rule.
\end{proof}

We observe that it is likely that adding the axiom scheme $S(\vec{t})\implies \Diamond S(\vec{t})$ to \qcalc will yield a weaker system since it is not clear how to derive $(S(\vec{t})\wedge R(\vec{t}))\implies \Diamond (S(\vec{t})\wedge R(\vec{t}))$ in such a system. Also, it is not clear whether $\QRCS_1$ allows cut-elimination. For the moment, we only have an $\mathsf{NP}$ upper bound to the complexity of $\QRCS_1$ yet it seem likely to also be $\mathsf{NP}$-complete.

The following theorem\footnote{From private correspondence we learned that Mitar Nedeljkovic independently proved this theorem and his proof is forthcoming.} follows from results in \cite{BorgesJoosten:2023:Escape} and determines the true quantified reflection logic of $\PA$. The theorem holds of course for a much wider class of theories.

\begin{theorem}\label{theorem:QTRLofPA}
$\TQRL(\PA) = \QRC$.
\end{theorem}

\begin{proof}
We closely follow the proof of Theorem \ref{theorem:TRLofPA} whence, for $A,B\in \qlang$ we need to prove $\la A,B\ra \in \TQRL(\PA) \Leftrightarrow A\vdash_{\QRC} B$. If $A\vdash_{\QRC} B$, again by a soundness theorem --this time Borges-Joosten's theorem, Theorem \ref{theorem:DashkovForQRC}--,  $\la A,B\ra \in \QRL (\PA)$. That is, $\Forall{\cdot\is} \PA \vdash \Forall{\theta} \Forall{\vec y, \vec z} (\Box_{B\isPA} \theta \to \Box_{A\isPA}\theta)$ whence, by soundness of $\PA$ also $\Forall{\cdot\is} \mathbb{N} \vDash \Forall{\theta} \Forall{\vec y, \vec z}(\Box_{B\isPA} \theta \to \Box_{A\isPA}\theta)$ hence $\la A,B\ra \in \TQRL (\PA)$.

Conversely, if $A\nvdash_{\QRC} B$ by modal completeness \ref{theorem:ModalCompletenesssQRCone}, we can find a constant domain tree-like counter model $\M = \la [1,n], R, V\ra$ with domain size $m$ so that for some valuation $g$ we have 
$\M, 1 \Vdash^g A$ and $\M, 1 \nVdash^g B$. Let $\ofsPA$ be the realization defined in Lemma \ref{theorem:QuantifiedSolovayEmbeddingModel} so that, in particular we have $\PA \vdash \lambda_1 \to
      A\ofsPA
        \subst{\vec y}{\vec{\overline{g(v)}}}
        \subst{\vec z_j}{\vec{\overline{j}}}$ and 
$\PA \vdash \lambda_1 \to
      \neg B\ofsPA
        \subst{\vec y}{\vec{\overline{g(v)}}}
        \subst{\vec z_j}{\vec{\overline{j}}}$. We now see that 
\begin{equation}\label{equation:AdoesNotImplyB}
\PA \nvdash A\ofsPA
        \subst{\vec y}{\vec{\overline{g(v)}}}
        \subst{\vec z_j}{\vec{\overline{j}}} \to 
        B\ofsPA
        \subst{\vec y}{\vec{\overline{g(v)}}}
        \subst{\vec z_j}{\vec{\overline{j}}} .\end{equation}
Suppose for a contradiction that \eqref{equation:AdoesNotImplyB} were false. Then $\PA \vdash \lambda_1 \to B\ofsPA
        \subst{\vec y}{\vec{\overline{g(v)}}}
        \subst{\vec z_j}{\vec{\overline{j}}} \wedge \neg B\ofsPA
        \subst{\vec y}{\vec{\overline{g(v)}}}
        \subst{\vec z_j}{\vec{\overline{j}}}$, in other words $\PA \vdash \neg \lambda_1$. By necessitation, $\PA \vdash \Box \neg \lambda_1$. One of the properties of $\lambda_i$ sentences gives us $\PA \vdash \lambda_0 \to \Diamond_\PA \lambda_1$. But since we just before concluded $\PA \vdash \Box \neg \lambda_1$, this would yield $\PA \vdash \neg \lambda_0$ which clearly contradicts $\mathbb{N}\vDash \lambda_0$. We have our contradiction and conclude \eqref{equation:AdoesNotImplyB}.

Let $\pi(u)$ be again the formula that is only true on Gödel numbers of axioms of $\PA$. We now define a theorization $\cdot\ois$ such that $S(\vec{t})\ois := \pi(u) \lor (u = \gnum{S(\vec{t})\ofs})$, and extend it to non-atomic formulas as before.

By an easy induction on $C$ it is proven in Lemma 8.8 of \cite{BorgesJoosten:2023:Escape} that
\begin{equation}\label{equation:same_thing}
     \PA \vdash
      \Forall{\theta} \Forall{\vec y, \vec z} (
        \Box_{C\oisPA} \theta \leftrightarrow \Box_\PA (C\ofsPA \to \theta)
      ).
  \end{equation}
We now see that $\mathbb{N}\nvDash (\Box_{A\oisPA} B\ofsPA)\subst{\vec y}{\vec{\overline{g(v)}}}
        \subst{\vec z_j}{\vec{\overline{j}}}$: if $\mathbb{N}\vDash (\Box_{A\oisPA} B\ofsPA)\subst{\vec y}{\vec{\overline{g(v)}}}
        \subst{\vec z_j}{\vec{\overline{j}}}$, by \eqref{equation:same_thing}, $\mathbb{N}\vDash \Box_\PA ({A\ofsPA} \to B\ofsPA)\subst{\vec y}{\vec{\overline{g(v)}}}
        \subst{\vec z_j}{\vec{\overline{j}}}$ whence \\
        $\PA \vdash ({A\ofsPA} \to B\ofsPA)\subst{\vec y}{\vec{\overline{g(v)}}}
        \subst{\vec z_j}{\vec{\overline{j}}}$ contradicting \eqref{equation:AdoesNotImplyB}.

Since clearly $\mathbb{N} \vDash (\Box_{B\oisPA} B\ofsPA) \subst{\vec y}{\vec{\overline{g(v)}}}
        \subst{\vec z_j}{\vec{\overline{j}}}$ we conclude
$\mathbb{N} \nvDash \big( \Box_{B\oisPA} B\ofsPA \to \Box_{A\oisPA} B\ofsPA\big)\subst{\vec y}{\vec{\overline{g(v)}}}
        \subst{\vec z_j}{\vec{\overline{j}}}$
whence
$\mathbb{N} \nvDash \Forall{\theta} \Forall{\vec y, \vec z} \big( \Box_{B\oisPA} \theta \ofsPA \to \Box_{A\oisPA} \theta \ofsPA\big)$ so that $\la A,B\ra \notin \TQRL (\PA)$ as was to be shown.
\end{proof}

\section{Conclusion}

We can combine the results of this paper with those known in the literature with respect to propositional provability and reflection logics yielding the following diagram below. The diagram consists of six blocks of three layers each. The top layer contains the arithmetical definition of the logic. The middle layer contains the proof system and the lower layer displays the computational complexity of logic.

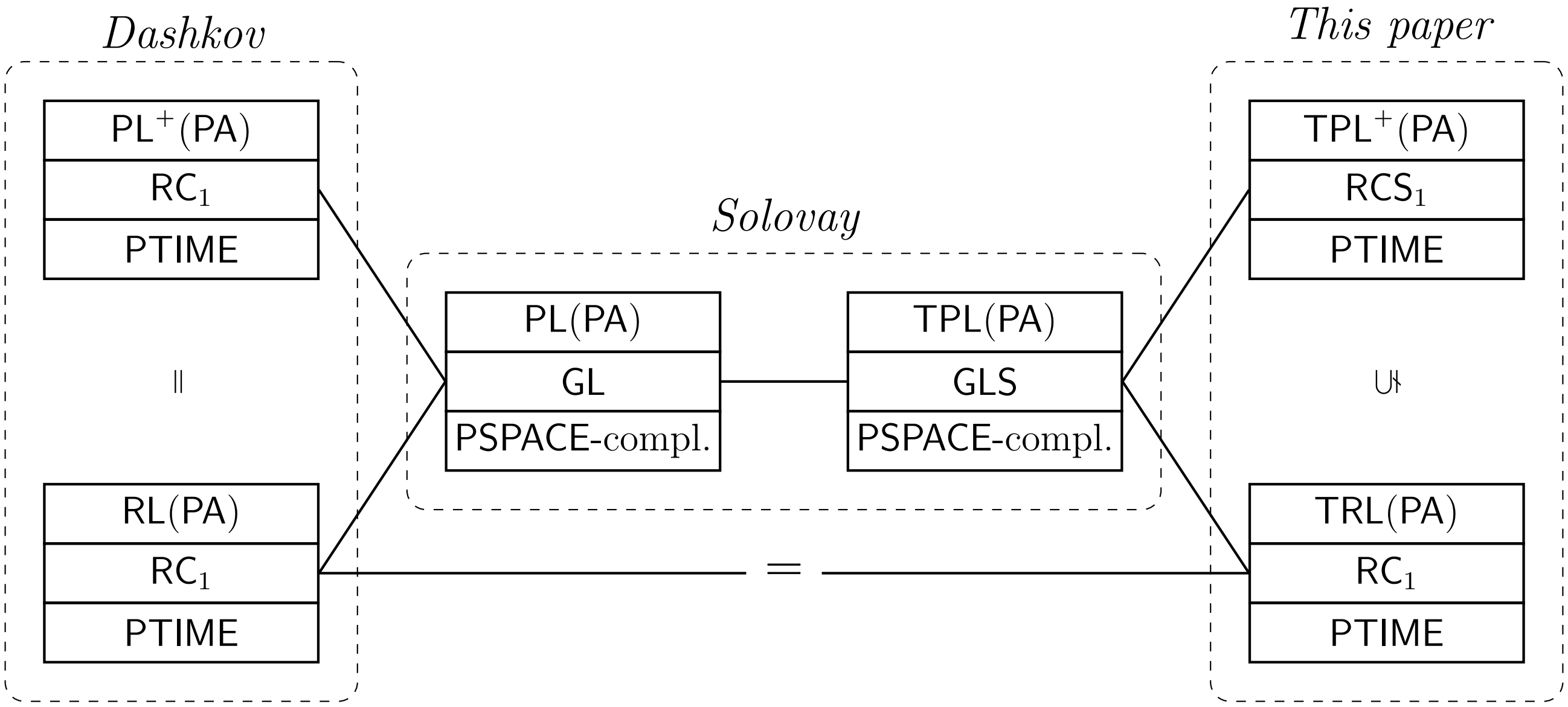
\begin{center}
\thediagram
\end{center}

\vspace{2cm}

For the quantified versions of these logics the diagram looks as follows. The "n.a." is written where there is no syntactic characterization of the logic given due to undecidability.

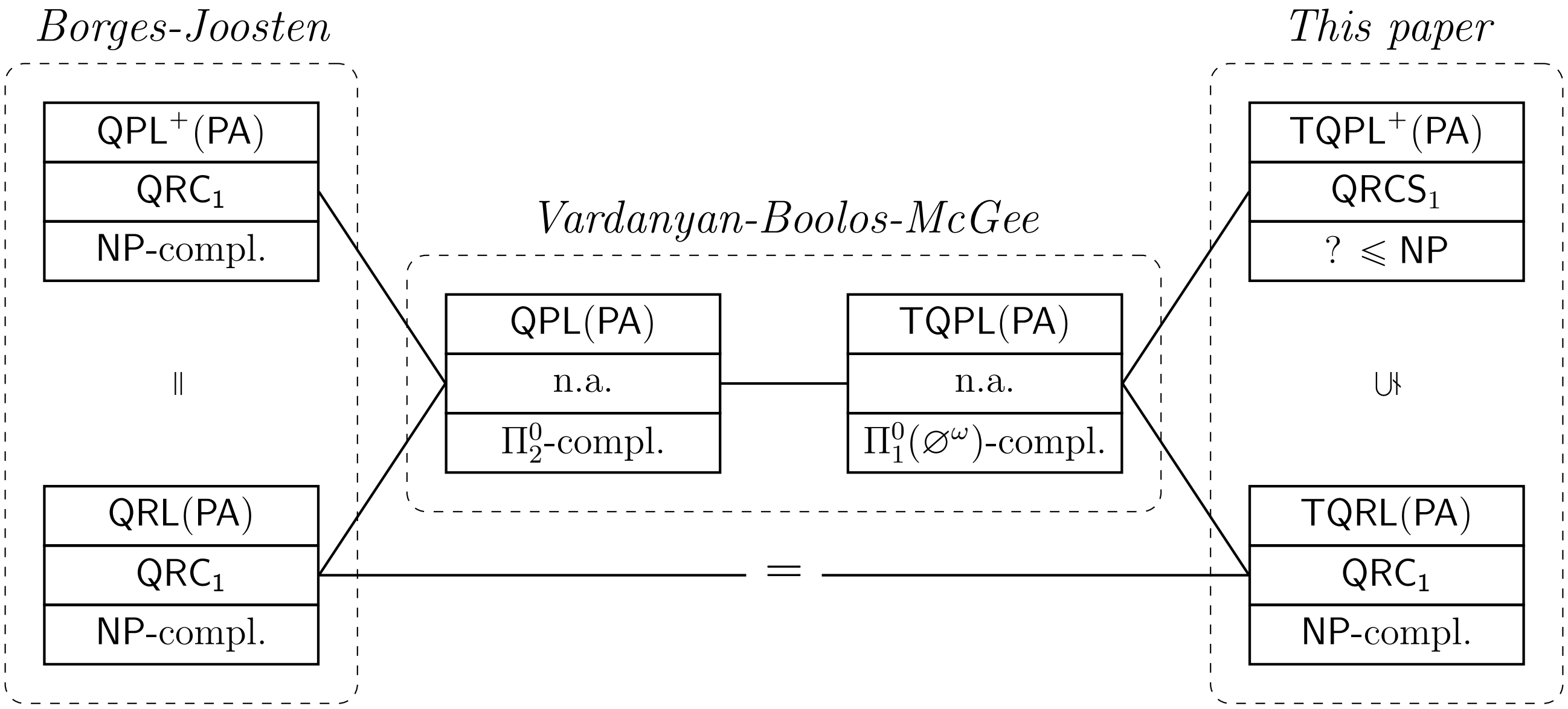
\begin{center}
\theOtherDiagram
\end{center}
Apart from these main results, the paper contains various minor contributions: we give a simplification of the \qcalc calculus by taking bound and free variables from different alphabets and, we give a slightly simplified semantics for $\QRC$.

\section{Acknowledgements}

We thank Sofia Santiago Fernández for discussions on Lemma \ref{theorem:ReflectionLemma} in the context of tree rewriting \cite{SantiagoFernandezJoosten:2026:TreeRewritingCalculi}.

The first author has received financial support through the projects PID2023-151396OB-I00 and PID2023-149556NB-I00 of the Spanish Ministry of Science and Innovation, through 2021 SGR 00348 of the \textit{Generalitat de Catalunya} and, through the Severo Ochoa and María de Maeztu Program for Centers and Units of Excellence in R\&D (CEX2020-001084-M), the Spanish State Research Agency. We thank CERCA Programme/Generalitat de Catalunya for institutional support.

The second author has received financial support through the project SERICS – Security and Rights in the CyberSpace PE0000014 within PNRR, M4C2 I.1.3, funded by the European Union - NextGenerationEU (MUR Code: 2022CY2J5S). We thank the European Mathematical Society and the Istituto Nazionale di Alta Matematica/INdAM – Group GNSAGA for institutional support. Additional financial support was provided by the EFC – Educating Future Citizens Network.


\bibliographystyle{apa-good}
\bibliography{LocalReferences}

\begin{thebibliography}{23}
\expandafter\ifx\csname natexlab\endcsname\relax\def\natexlab#1{#1}\fi
\expandafter\ifx\csname url\endcsname\relax
  \def\url#1{{\tt #1}}\fi
\expandafter\ifx\csname urlprefix\endcsname\relax\def\urlprefix{URL }\fi

\bibitem[{Artemov(1985)}]{Artemov:1985:NonArithmeticityTQPL}
Artemov, S.~N. (1985).
\newblock Nonarithmeticity of truth predicate logics of provability.
\newblock {\em Doklady Akademii Nauk SSSR\/}, {\em 284\/}(2), 270--271.
\newblock In Russian. English translation in Soviet Mathematics Doklady 33:403--405, 1985.

\bibitem[{Beklemishev(2014)}]{Beklemishev:2014:PositiveLogicsUniformReflection}
Beklemishev, L.~D. (2014).
\newblock Positive provability logic for uniform reflection principles.
\newblock {\em Annals of Pure and Applied Logic\/}, {\em 165\/}(1), 82--105.

\bibitem[{Beklemishev et~al.(2014)Beklemishev, Fern\'andez-Duque, \& Joosten}]{BeklemishevFernandezJoosten:2014:LinearlyOrderedGLP}
Beklemishev, L.~D., Fern\'andez-Duque, D., \& Joosten, J.~J. (2014).
\newblock {On provability logics with linearly ordered modalities}.
\newblock {\em Studia Logica\/}, {\em 102\/}, 541--566.

\bibitem[{Boolos(1993)}]{Boolos:1993:LogicOfProvability}
Boolos, G.~S. (1993).
\newblock {\em The {L}ogic of {P}rovability\/}.
\newblock Cambridge: Cambridge University Press.

\bibitem[{Boolos \& McGee(1987)}]{BoolosMcGee:1987:DegreeOfPredPL}
Boolos, G.~S., \& McGee, V.~R. (1987).
\newblock The degree of the set of sentences of predicate provability logic that are true under every interpretation.
\newblock {\em The Journal of Symbolic Logic\/}, {\em 52\/}, 165--171.

\bibitem[{Chagrov(1985)}]{Chagrov:1985:GLPSPACE}
Chagrov, A.~V. (1985).
\newblock On complexity of propositional logics.
\newblock In {\em Complexity problems of mathematical logic\/}, Collect. sci. Works, (pp. 80--90). Kalinin.
\newblock Zbl 0615.03023.

\bibitem[{Dashkov(2012)}]{Dashkov:2012:PositiveFragment}
Dashkov, E.~V. (2012).
\newblock {On the {P}ositive {F}ragment of the {P}olymodal {P}rovability {L}ogic GLP}.
\newblock {\em Mathematical Notes\/}, {\em 91\/}(3-4), 318--333.

\bibitem[{{de Almeida Borges} \& Joosten(2020)}]{BorgesJoosten:2020:QRC1AiML}
{de Almeida Borges}, A., \& Joosten, J.~J. (2020).
\newblock Quantified reflection calculus with one modality.
\newblock In N.~Olivetti, R.~Verbrugge, S.~Negri, \& G.~Sandu (Eds.) {\em Advances in Modal Logic 13\/}, (pp. 13--32). College Publications.

\bibitem[{de~Almeida~Borges \& Joosten(2024)}]{BorgesJoosten:2024:SPLHA}
de~Almeida~Borges, A., \& Joosten, J.~J. (2024).
\newblock {Strictly Positive Fragments of the Provability Logic of Heyting Arithmetic}.
\newblock {\em Studia Logica\/}.

\bibitem[{de~Almeida Borges~Borges \& Joosten(2023)}]{BorgesJoosten:2023:Escape}
de~Almeida Borges~Borges, A., \& Joosten, J.~J. (2023).
\newblock An escape from {V}ardanyan's {T}heorem.
\newblock {\em The Journal of Symbolic Logic\/}, {\em 88\/}, 1613--1638.

\bibitem[{de~Jongh et~al.(1991)de~Jongh, Jumelet, \& Montagna}]{JonghJumeletMontagna:1991}
de~Jongh, D., Jumelet, M., \& Montagna, F. (1991).
\newblock On the proof of {S}olovay's theorem.
\newblock {\em Studia Logica\/}, {\em 50\/}, 51--69.

\bibitem[{G{\"o}del(1931)}]{Godel:1931:Incompleteness}
G{\"o}del, K. (1931).
\newblock {\"U}ber formal unentscheidbare {S}\"atze der {P}rincipia {M}athematica und verwandter {S}ysteme {I}.
\newblock {\em Monatshefte f\"ur Mathematik\/}, {\em 38-38\/}, 173--198.

\bibitem[{McGee(1985)}]{McGee:1985:TruthAndNecessityPhD}
McGee, V.~R. (1985).
\newblock {\em Truth and Necessity in Partially Interpreted Languages\/}.
\newblock Ph.D. thesis, University of California, Berkeley.

\bibitem[{Montagna(1984)}]{Montagna:1984:OnQPL}
Montagna, F. (1984).
\newblock The predicate modal logic of provability.
\newblock {\em Notre Dame Journal of Formal Logic\/}, {\em 25\/}(2), 179--189.

\bibitem[{Nedeljković(2026)}]{Nedeljkovic:2026:sequentcalculusquantifiedreflectionArxiv}
Nedeljković, M. (2026).
\newblock A sequent calculus for the quantified reflection calculus $\mathrm{QRC}_1$: Cut-elimination, interpolation, and np-completeness.
\newline\urlprefix\url{https://arxiv.org/abs/2611.33345}

\bibitem[{Perini~Brogi \& Joosten(2026{\natexlab{a}})}]{PeriniJoosten:2026:ModularQRC}
Perini~Brogi, C., \& Joosten, J.~J. (2026{\natexlab{a}}).
\newblock Modular proof analysis and cut elimination for the reflection calculi $\mathsf{RC}_1$ and $\mathsf{QRC}_1$.
\newline\urlprefix\url{https://doi.org/10.48550/arXiv.2611.01248}

\bibitem[{Perini~Brogi \& Joosten(2026{\natexlab{b}})}]{PeriniJoosten:2026:ModularQRCArXivVersion2}
Perini~Brogi, C., \& Joosten, J.~J. (2026{\natexlab{b}}).
\newblock Modular proof analysis of unimodal reflection calculi.
\newline\urlprefix\url{https://doi.org/10.48550/arXiv.2611.01248v2}

\bibitem[{Perini~Brogi \& Joosten(2027)}]{PeriniJoosten:2027:ModelsComplexityQRC}
Perini~Brogi, C., \& Joosten, J.~J. (2027).
\newblock Computational complexity, proof search and effective countermodel construction for $\mathrm{QRC}_1$.
\newblock Forthcoming.

\bibitem[{Santiago-Fern{\'a}ndez et~al.(2026)Santiago-Fern{\'a}ndez, Fern{\'a}ndez-Duque, \& Joosten}]{SantiagoFernandezJoosten:2026:TreeRewritingCalculi}
Santiago-Fern{\'a}ndez, S., Fern{\'a}ndez-Duque, D., \& Joosten, J.~J. (2026).
\newblock Tree rewriting calculi for strictly positive logics.
\newblock {\em ACM Transactions on Computational Logic\/}, {\em 28\/}(1), 1--29.

\bibitem[{Segerberg(1971)}]{Segerberg:1971}
Segerberg, K. (1971).
\newblock An essay in classical modal logic.
\newblock {\em Filosofiska F\"oreningen och Filosofiska Institutionen vid Uppsala Universitet\/}.

\bibitem[{Solovay(1976)}]{Solovay:1976}
Solovay, R.~M. (1976).
\newblock Provability interpretations of modal logic.
\newblock {\em Israel Journal of Mathematics\/}, {\em 28\/}, 33--71.

\bibitem[{{\v{S}}vejdar(2003)}]{Svejdar:2003:GLWithOneAtomPSPACE}
{\v{S}}vejdar, V. (2003).
\newblock The decision problem of provability logic with only one atom.
\newblock {\em Archive for Mathematical Logic\/}, {\em 42\/}(8), 763--768.
\newline\urlprefix\url{https://doi.org/10.1007/s00153-003-0180-4}

\bibitem[{Vardanyan(1986)}]{Vardanyan:1986:ArithComplexityProvLogics}
Vardanyan, V.~A. (1986).
\newblock Arithmetic complexity of predicate logics of provability and their fragments.
\newblock {\em Doklady Akad. Nauk SSSR\/}, {\em 288\/}(1), 11--14.
\newblock In Russian. English translation in Soviet Mathematics Doklady 33, 569--572 (1986).

\end{thebibliography}

\end{document}